\documentclass[11pt]{article}
	
\makeatletter
\renewcommand\section{\@startsection {section}{1}{\z@}%
                                   {-3.5ex \@plus -1ex \@minus -.2ex}%
                                   {2.3ex \@plus.2ex}%
                                   {\normalfont\fontfamily{phv}\fontsize{16}{19}\bfseries}}
\renewcommand\subsection{\@startsection{subsection}{2}{\z@}%
                                     {-3.25ex\@plus -1ex \@minus -.2ex}%
                                     {1.5ex \@plus .2ex}%
                                     {\normalfont\fontfamily{phv}\fontsize{14}{17}\bfseries}}
\renewcommand\subsubsection{\@startsection{subsubsection}{3}{\z@}%
                                    {-3.25ex\@plus -1ex \@minus -.2ex}%
                                     {1.5ex \@plus .2ex}%
                                     {\normalfont\normalsize\fontfamily{phv}\fontsize{14}{17}\selectfont}}
\makeatother

\usepackage{latexsym}
\usepackage{graphicx}
\usepackage[T1]{fontenc}

\usepackage{amsmath}
\usepackage{amsfonts}
\usepackage{amssymb}
\usepackage{amsbsy}
\usepackage{amsthm}
\usepackage{algorithm}
\usepackage{algorithmic}
\usepackage[svgnames]{xcolor}
\usepackage{subfig}

\usepackage[pdftex,colorlinks=true,urlcolor=blue,citecolor=black,anchorcolor=black,linkcolor=black]{hyperref}

\usepackage{amsmath}
\usepackage{graphicx}
\usepackage{enumerate}
\usepackage[numbers]{natbib}
\usepackage{url} % not crucial - just used below for the URL
\usepackage{xcolor}
\usepackage{bm}
\usepackage{multicol}
\usepackage{lipsum}
\usepackage{mwe}
\usepackage{graphicx}
\usepackage{subfig}
\usepackage{amssymb}
\usepackage{amsthm}
\usepackage{amsfonts}
\usepackage{epstopdf}
\usepackage{algorithm}
\usepackage{booktabs}
\usepackage{enumitem}
\usepackage{color,soul}
\usepackage{multirow}
\usepackage{epstopdf}
\usepackage{pifont}

\newtheorem{theorem}{Theorem}[section]
\newtheorem{lemma}[theorem]{Lemma}
\newtheorem{corollary}[theorem]{Corollary}

\newtheorem{assumption}{Assumption}

\newtheorem{remark}{Remark}

\newcommand{\multE}{\bm{y}}
\newcommand{\multI}{\bm{z}}
\newcommand{\MultE}{\bm{Y}}

\newcommand{\mcI}{\mathcal{I}}
\newcommand{\mcE}{\mathcal{E}}
\newcommand{\mcL}{\mathcal{L}}
\newcommand{\mcS}{\mathcal{S}}
\newcommand{\mcX}{\mathcal{X}}
\newcommand{\mbR}{\mathbb{R}}
\newcommand{\mbP}{\mathbb{P}}
\newcommand{\mbE}{\mathbb{E}}
\newcommand{\stdmin}{\sigma_{\mathrm{min}}}
\newcommand{\kd}{\kappa_{\mathrm{d}}}
\newcommand{\kmfe}{\kappa_\mathrm{mfe}}
\newcommand{\Fbar}{\bar F}
\newcommand{\sighat}{\hat\sigma}
\newcommand{\bx}{\bm{x}}
\newcommand{\bs}{\bm{s}}
\newcommand{\bbeta}{\bm{\beta}}
\newcommand{\bS}{\bm{S}}
\newcommand{\an}{a^\mathrm{n}}
\newcommand{\ad}{a^\mathrm{d}}
\newcommand{\ap}{a^\mathrm{p}}
\newcommand{\bsn}{\tilde {\bm{s}}^\mathrm{n}}
\newcommand{\bsnx}{\tilde {\bm{s}}^{\mathrm{n}x}}
\newcommand{\bsnv}{\tilde {\bm{s}}^{\mathrm{n}v}}
\newcommand{\bStx}{\tilde {\bm{S}}^{\mathrm{t}x}}
\newcommand{\bStv}{\tilde {\bm{S}}^{\mathrm{t}v}}
\newcommand{\bStN}{\tilde{\bm{S}}^{\mathrm{tN}}}
\newcommand{\bstN}{\tilde {\bm{s}}^\mathrm{tN}}
\newcommand{\bsnN}{\tilde {\bm{s}}^\mathrm{nN}}
\newcommand{\bsnR}{\tilde {\bm{s}}^\mathrm{nR}}
\newcommand{\bst}{\tilde {\bm{s}}^\mathrm{t}}
\newcommand{\bstv}{\tilde {\bm{s}}^{\mathrm{t}v}}
\newcommand{\bsttop}{(\tilde {\bm{s}}^\mathrm{t})^\top}
\newcommand{\bSx}{\bm{S}^{x}}
\newcommand{\bSv}{\bm{S}^{v}}
\newcommand{\bsv}{\bm{s}^v}
\newcommand{\bGB}{\bm{G}^{\mathrm{B}}}
\newcommand{\bgB}{\bm{g}^{\mathrm{B}}}
\newcommand{\bsx}{\bm{s}^x}
\newcommand{\bxi}{\bm{\xi}}
\newcommand{\bX}{\bm{X}}
\newcommand{\bXs}{\bm{X}^{\mathrm{s}}}
\newcommand{\bV}{\bm{V}}
\newcommand{\btilS}{\tilde{\bm{S}}}
\newcommand{\btilSx}{\tilde{\bm{S}}^{x}}
\newcommand{\btilSv}{\tilde{\bm{S}}^{v}}
\newcommand{\btilsv}{\tilde {\bm{s}}^v}
\newcommand{\btilsx}{\tilde {\bm{s}}^x}
\newcommand{\sfU}{\mathsf{U}}
\newcommand{\sfH}{\mathsf{H}}
\newcommand{\sfI}{\mathsf{I}}

\newcommand{\sfA}{\mathsf{A}}
\newcommand{\sfJ}{\mathsf{J}}
\newcommand{\bv}{\bm{v}}
\newcommand{\bG}{\bm{G}}
\newcommand{\bc}{\bm{c}}
\newcommand{\bh}{\bm{h}}
\newcommand{\be}{\bm{e}}
\newcommand{\bone}{\bm{1}}
\newcommand{\mnn}{m^{\mathrm{nn}}}
\newcommand{\mnq}{m^{\mathrm{n0}}}
\newcommand{\Mtt}{M^{\mathrm{tt}}}
\newcommand{\Mtq}{M^{\mathrm{t0}}}
\newcommand{\Phiq}{\Phi^{0}}
\newcommand{\Phis}{\Phi^{\mathrm{s}}}
\newcommand{\ab}{a^\mathrm{b}}
\newcommand{\bsnC}{\tilde{\bm{s}}^{\mathrm{nC}}}
\newcommand{\bStC}{\tilde{\bm{S}}^{\mathrm{tC}}}
\newcommand{\hatdeln}{\hat\Delta^{\mathrm{n}}}
\newcommand{\hatdelt}{\hat\Delta^{\mathrm{t}}}
\newcommand{\Mq}{M^{0}}
\newcommand{\Ms}{M^{\mathrm{s}}}
\newcommand{\Qq}{Q^{0}}
\newcommand{\Qn}{Q^{\mathrm{n}}}
\newcommand{\mba}{m^{\mathrm{b}}}
\newcommand{\mbaq}{m^{\mathrm{b0}}}
\newcommand{\mban}{m^{\mathrm{bn}}}
\newcommand{\sigmac}{\varsigma^{\mathrm{C}}}
\newcommand{\sigmab}{\varsigma^{\mathrm{B}}}
\newcommand{\sigmaxb}{\varsigma^\mathrm{B}_\mathrm{max}}
\newcommand{\hatan}{{\hat a}^\mathrm{n} }
\newcommand{\hatat}{{\hat a}^\mathrm{t} }

\newcommand{\kncr}{\kappa_\mathrm{ncr}}
\newcommand{\ktcr}{\kappa_\mathrm{tcr}}
\newcommand{\kLg}{\kappa_{\mathrm{L}g}}
\newcommand{\kLc}{\kappa_{\mathrm{L}c}}
\newcommand{\kLh}{\kappa_{\mathrm{L}h}}
\newcommand{\kug}{\kappa_{\mathrm{u}g}}
\newcommand{\kuc}{\kappa_{\mathrm{u}c}}
\newcommand{\kuh}{\kappa_{\mathrm{u}h}}
\newcommand{\kuA}{\kappa_{\mathrm{u}\sfA}}
\newcommand{\kuJ}{\kappa_{\mathrm{u}\sfJ}}
\newcommand{\kmge}{\kappa_\mathrm{mge}}
\newcommand{\kuH}{\kappa_{\mathrm{u}\sfH}}

\newcommand{\CuV}{C_\mathrm{uV}}
\newcommand{\fmin}{f_\mathrm{min}}
\newcommand{\kmlv}{\kappa_\mathrm{mlv}}
\newcommand{\kmtn}{C_\mathrm{mtn}}
\newcommand{\kmtb}{C_\mathrm{mtb}}
\newcommand{\kmtnhat}{\hat{\kappa}_\mathrm{mtn}}
\newcommand{\knsd}{{\kappa}_\mathrm{nsd}}
\newcommand{\kbon}{{C}_\mathrm{bon}}
\newcommand{\kbonhat}{{\hat\kappa}_\mathrm{bon}}
\newcommand{\krcthat}{{\hat \kappa}_\mathrm{rct}}
\newcommand{\knmr}{\kappa_\mathrm{nmr}}
\newcommand{\ktmr}{\kappa_\mathrm{tmr}}
\newcommand{\kmtbhat}{{\hat\kappa}_\mathrm{mtb}}
\newcommand{\kmav}{{\kappa}_\mathrm{mav}}
\newcommand{\kPsi}{{C}_\Psi}
\newcommand{\kPsione}{{\kappa}_{\Psi_1}}
\newcommand{\kPsitwo}{{\kappa}_{\Psi_2}}
\newcommand{\sigmax}{C_{\varsigma_\mathrm{max}}}
\newcommand{\kflm}{\kappa_\mathrm{flm}}
\newcommand{\ke}{\kappa_\mathrm{e}}
\newcommand{\krhoone}{\kappa_{\rho_1}}
\newcommand{\krhotwo}{\kappa_{\rho_2}}
\newcommand{\kDmin}{\kappa_\mathrm{\sfU\mathrm{min}}}
\newcommand{\bSt}{\tilde{\bm{S}}^{\mathrm{t}}}
\newcommand{\mn}{m^{\mathrm{n}}}
\newcommand{\Mt}{M^{\mathrm{t}}}
\newcommand{\atg}{a^\mathrm{t}}
\newcommand{\trdec}{\gamma_\mathrm{dec}}
\newcommand{\trinc}{\gamma_\mathrm{inc}}

\newcommand{\svmin}{\nu_{\min}}        % smallest singular value (was \sigma_min)
\newcommand{\svmax}{\nu_{\max}}        % largest singular value (was \sigma_max)

\newcommand{\pE}{p^{\mathrm{E}}}                                     % number of equality constraints (was p)
\newcommand{\pI}{p^{\mathrm{I}}}                                     % number of inequality constraints (was m)
\newcommand{\sfHB}{\mathsf{H}^{\mathrm{B}}}                          % Hessian of the scaled barrier model (was \sfW, W)
\newcommand{\bcB}{\bm{c}^{\mathrm{B}}}                                % constraint vector (c; h+V) (was \br, r)
\newcommand{\sfAB}{\mathsf{A}^{\mathrm{B}}}                           % scaled constraint Jacobian (was \sfR, R)
\newcommand{\sfABN}{\mathsf{A}^{\mathrm{B}\mathrm{N}}}                         % orthonormal null-space basis of A^B (was \sfRN, R^N); replaces the projector P
\newcommand{\sfAN}{\mathsf{A}^{\mathrm{N}}}   % orthonormal null-space basis of A_k, as in the equality-constrained paper (replaces the projector P^A)

\newcommand{\bGBN}{\bm{G}^{\mathrm{B}\mathrm{N}}}                              % reduced gradient (was \bGN, G^N)
\newcommand{\sfHBN}{\mathsf{H}^{\mathrm{B}\mathrm{N}}}                         % reduced Hessian (was \sfWN, W^N)
\newcommand{\kbV}{\kappa_\mathrm{bV}}                                 % slack threshold, deterministic (was \vhat, \hat v)
\newcommand{\kABmin}{\kappa_{\mathsf{A}^{\mathrm{B}}\mathrm{min}}}    % lower bound on the singular values of A^B (was \kRmin)
\newcommand{\kABmaxhat}{\hat\kappa_{\mathsf{A}^{\mathrm{B}}\mathrm{max}}} % upper bound on A^B for slacks below the threshold, deterministic (was \kRmaxhat)
\newcommand{\CABmax}{C_{\mathsf{A}^{\mathrm{B}}\mathrm{max}}}         % upper bound on A^B, random (was \kRmax)
\newcommand{\kuHB}{\kappa_{\mathrm{u}\mathsf{H}^{\mathrm{B}}}}        % upper bound on H^B (was \kuW)
\newcommand{\Crcs}{C_\mathrm{rcs}}                                    % threshold on the constraint vector; random through C_bon (was \krcs, kappa_rcs)
\newcommand{\appA}{A}   % letter of the appendix on the Cauchy decrease
\newcommand{\appB}{B}   % letter of the appendix with the deferred proofs

\DeclareMathOperator*{\argmin}{arg\,min}

\begin{document}
    
        \title{\bf An Adaptive Sampling Interior-Point Trust-Region Method for Derivative-Free Stochastic Optimization with General Constraints}
        \author{Nicole Felice, Sara Shashaani\footnote{North Carolina State University, Raleigh, NC 27695, USA} , and Lindon Roberts\footnote{University of Melbourne, Melbourne, Australia } }%\\ 
%			{\scriptsize $^a$ Fitts Dept. of Industrial \& System Eng., North Carolina State University, Raleigh, NC 27695, USA} \\ 
%			\scriptsize $^b$ Dept. of Statistics, Purdue University, West Lafayette, IN 47907, USA } }
        \date{}
        \maketitle
        \bigskip
    
\begin{abstract}
We consider nonlinear optimization problems in which the objective is an expectation that can only be estimated from noisy function evaluations, such as the output of a stochastic simulation, while the equality and inequality constraints are deterministic with available derivatives. We propose a derivative-free interior-point trust-region method for this setting. Inequality constraints are handled with slack variables and a logarithmic barrier, steps are computed by a composite-step sequential quadratic programming scheme of Byrd--Omojokun type, and the local quadratic models of the objective are built from sample averages whose sample sizes adapt to the trust-region radius and the local variability. Under sub-exponential noise, the estimates are eventually accurate with probability one, so the analysis can follow sample paths. Its main obstacle is that re-estimating the objective at an accepted point breaks the monotone decrease of the merit function on which the deterministic theory relies; we absorb this error into a model decrease that is bounded below whatever the size of the slack variables. We prove that, almost surely, the slack variables remain bounded, the penalty parameter is eventually constant, the trust-region radius converges to zero, and a subsequence of the iterates satisfies the first-order optimality conditions in the limit.

\end{abstract}
        
\noindent%

%\newpage
%\spacingset{1.5} % DON'T change the spacing!

% note to associate editor 
\section{INTRODUCTION}
Consider  the constrained stochastic optimization problem
\begin{align}
\min_{\bx\in\mbR^d} \quad & f(\bx):=\mbE[F(\bx,\bxi)]\label{eq:stoch ineq opt prob} \\
\text{subject to}\quad
& c_i(\bx) = 0 \quad \text{for } i \in \mathcal{E},  \notag\\
&h_i(\bx) \leq 0 \quad \text{for } i \in \mathcal{I},\notag
\end{align}
with $|\mcE|=\pE$ equality and $|\mcI|=\pI$ inequality constraints. The objective $f:\mbR^d\to\mbR$ is not available in closed form. It can only be estimated by averaging realizations of $F:\mathbb{R}^d\times\Xi\to\mathbb{R}$ at a given $\bx$, namely, $F(\bx,\bxi_1),F(\bx,\bxi_2),\dots$ of a stochastic oracle, typically a Monte Carlo simulation, and no derivative information on $f$ or $F$ is available. The constraint functions $\bc:=(c_1,\dots,c_{\pE})$ and $\bh:=(h_1,\dots,h_{\pI})$, in contrast, are deterministic and smooth, and their values and Jacobians can be computed exactly.

This setting is common in simulation optimization. The performance of a system, such as an expected cost, delay or loss, has to be simulated, while the restrictions on the design are known explicitly: budgets and capacities, balance equations, physical or regulatory limits. One example is the stochastic activity network problem studied in \cite{Felice2026}, in which the mean task durations of a project are chosen to minimize the expected length of its longest path subject to a budget; imposing the budget as an upper limit, or adding bounds on the durations, gives a problem of the form \eqref{eq:stoch ineq opt prob}. %\sscomment{Suggested example; replace with the test problem of the numerical section if there is one.} 
Treating such constraints explicitly, instead of folding them into the simulation as penalties, lets an algorithm use their derivatives and keeps the simulation effort for the objective.

For deterministic problems with derivatives, sequential quadratic programming (SQP) methods are a standard tool for nonlinear constraints \cite{Conn2000,nocedal2006numerical}. Inequality constraints can be brought into a trust-region SQP framework through an interior-point reformulation: slack variables turn the inequalities into equalities, a logarithmic barrier keeps the slacks positive, and each barrier problem is solved approximately with Byrd--Omojokun composite steps \cite{Byrd1999,Omojokun1989}. This approach has global convergence guarantees \cite{Byrd2000} and underlies the KNITRO solver \cite{Byrd2006}.

When the objective is noisy and derivative-free, a trust-region method builds its local model from estimated function values, and the central design question is how accurate these estimates need to be. In adaptive sampling trust-region methods \cite{Shashaani2018}, the number of replications at a point is not fixed in advance: sampling continues until the estimated standard error falls below a threshold tied to the trust-region radius. Under suitable conditions on the noise, the estimates, and hence the models built from them, are then eventually accurate on almost every sample path, so that the long-run behavior of the algorithm can be studied with the tools of deterministic trust-region theory \cite{Shashaani2018,Ha2025}. In \cite{Felice2026} we combined adaptive sampling with a Byrd--Omojokun step to obtain SQP-ASTRO-DF, a method for \eqref{eq:stoch ineq opt prob} with equality constraints only, and proved that it converges almost surely to first-order stationary points.

In this paper we extend SQP-ASTRO-DF to inequality constraints following the interior-point approach of \cite{Byrd1999,Byrd2000}; we call the resulting method C-ASTRO-DF. At each iteration the algorithm estimates the objective at a set of interpolation points, with adaptively chosen sample sizes, and builds a quadratic model. It then computes a normal step, which reduces the linearized constraint violation, and a tangential step, which reduces the model of the barrier function. Both steps are taken in variables in which the slacks are scaled by their current values, and a fraction-to-the-boundary rule keeps the slacks positive. The trial point is accepted or rejected by comparing the estimated reduction in an $\ell_2$ merit function with the reduction predicted by the model, together with a criticality test that ties the trust-region radius to a measure of stationarity.

Inequality constraints make the analysis substantially different from that of \cite{Felice2026}, for three reasons. First, because of the slack scaling, the constraint Jacobian of the subproblem depends on the size of the slacks, so bounds that were assumptions on the problem in the equality-constrained case now depend on the iterates. Second, the merit function contains the barrier term, which is unbounded below as the slacks grow, and it changes whenever the penalty or the barrier parameter is updated. Third, as in \cite{Felice2026}, the objective value at the current iterate is estimated at every iteration, with a new sample size, so the estimated merit function need not decrease from one successful iteration to the next. %\lrcomment{this last point isn't a difference to the equality-constrained case \cite{Felice2026}, just the deterministic case}. 
What is new here is its interaction with the barrier term: the argument used in \cite{Byrd2000} to show that the slack variables remain bounded sums the decrease of the merit function over the iterations; with noisy estimates, this sum collects an estimation error at every step.

Our contributions are the following.
\begin{enumerate}
\item We propose an adaptive sampling interior-point trust-region algorithm for \eqref{eq:stoch ineq opt prob} that uses only noisy evaluations of the objective and exact evaluations of the constraints and their Jacobians (Algorithm~\ref{alg: sqp}).
\item We prove that the slack variables remain bounded with probability one (Lemma~\ref{lem: V bounded}) instead of assuming it; in \cite{fang2026}, by comparison, an upper bound on the slack variables follows from the assumptions.  
The proof has two ingredients. The first is a lower bound on the model decrease at successful iterations that is proportional to the squared trust-region radius and holds whatever the size of the slacks (Lemmas~\ref{lem: bound mn large V} and~\ref{lem: bound M successful small V}). The second is that the sampling rule makes the error committed when the incumbent is estimated anew a small fraction of that decrease, so that the error is absorbed iteration by iteration and never has to be summed.
\item We prove that, with probability one, the penalty parameter is eventually constant (Lemma~\ref{cor: wsc cor 1}), the trust-region radius converges to zero (Lemma~\ref{lem: wsc lemma 7}), and the first-order optimality conditions of \eqref{eq:stoch ineq opt prob} hold in the limit along a subsequence of the iterates (Theorem~\ref{th: main}). 
\end{enumerate}
The noise is assumed to have sub-exponential tails and need not be bounded. All our results are obtained along sample paths: with probability one, after a random but finite number of iterations, every estimate used by the algorithm is accurate enough for the arguments of deterministic trust-region theory to apply. Several constants in the analysis are therefore random variables, yet finite with probability one.

The paper is organized as follows. Section~\ref{sec:related} reviews related work. Section~\ref{sec:prelim} introduces the barrier reformulation, the adaptive sampling rule, the local models and our assumptions. Section~\ref{sec:alg} presents the algorithm. Section~\ref{sec:conv} contains the convergence analysis, and Section~\ref{sec:conclusion} concludes.

\paragraph{Notation.} Vectors are written in bold and matrices in upper-case sans serif. A vector is written with parentheses, as in $\bv=(v_1,\dots,v_{\pI})$, and $(\bm{a};\bm{b})$ stacks the vectors $\bm{a}$ and $\bm{b}$ in one column; square brackets are reserved for extracting entries. Thus $[\bv]_i$ is the $i$th component of a vector, as in $[\bX_k]_i(=X_{k,i})$, $[\mathsf{A}]_i$ is the $i$th row of a matrix, and $[\nabla^2\bc(\bx)]_i=\nabla^2c_i(\bx)$ is the Hessian of the $i$th component of a vector-valued function. %When a vector is introduced through its components, as in $\bbeta=(\beta_0,\beta_1,\dots,\beta_{2d})$, the components are written directly as $\beta_i$. 
The $i$th coordinate vector is $\be^i$, the vector of ones is $\bone$, the zero vector is $\bm{0}$ and the identity matrix is $\sfI$; $\|\cdot\|$ is the Euclidean norm of a vector and the spectral norm of a matrix. The smallest and largest singular values of a matrix $\mathsf{A}$ are $\svmin(\mathsf{A})$ and $\svmax(\mathsf{A})$; the letter $\sigma$ is reserved for standard deviations. %The numbers of equality and inequality constraints are $\pE$ and $\pI$. 
A superscript $\mathrm{B}$ marks the quantities of the barrier subproblem in the scaled variables of Section~\ref{sec:alg}, namely $\bGB_k$, $\sfHB_k$, $\bcB_k$, $\sfAB_k$ and $\sfABN_k$; they play the roles of $\bG_k$, $\sfH_k$, $\bc_k$, $\sfA_k$ and $\mathsf{A}^{\mathrm{N}}_k$ in \cite{Felice2026}. 

Upper-case letters denote random quantities and lower-case letters deterministic ones, with the following convention for quantities indexed by the iteration $k$. Once the iterate $(\bX_k,\bV_k)$ and the radius $\Delta_k$ are known, a quantity is written in upper case if it also depends on the replications simulated during iteration $k$, and in lower case if it is determined by the iterate alone (the sigma-algebra of all past information up to iteration $k$). A pair such as $(\bG_k,\bm{g}_k)$, $(Q_k,q_k)$ or $(\MultE_k,\multE_k)$ consists of an estimated quantity and its counterpart computed with the exact objective. Deterministic functions keep their lower-case name when they are evaluated at a random point, as in $f_k^i=f(\bX_k^i)$. %Matrices are always upper case, and Greek letters such as $\rho_k$, $\pi_k$ and $\varsigma_k$ are exempt from the convention; we say in the text when they are random.

For a sequence of events $\{E_k\}$, ``$E_k$ i.o.'' means that $E_k$ occurs for infinitely many $k$. We say that a property holds \emph{for all sufficiently large $k$} if, with probability one, there is a finite random index beyond which it holds. % \ssedit{Constants denoted by $\kappa$ with a subscript are deterministic; quantities denoted by $C$ with a subscript are random variables that are finite with probability one (see the beginning of Section~\ref{sec:conv}).}

\section{Literature Review}\label{sec:related}
% SQP-type methods for deterministic, derivative-based optimization are well-established \cite{Conn2000,nocedal2006numerical}.
% In particular, we are motivated by the interior-point approach of \cite{Byrd1999} for handling inequality constraints in this framework, using a Byrd--Omojokun step calculation for the equality-constrained problem \cite{Omojokun1989}.
% This approach has convergence guarantees \cite{Byrd2000} and is practically successful, being used as the basis for the KNitro solver \cite{Byrd2006}.
The deterministic interior-point SQP methods that motivate our approach \cite{Byrd1999,Byrd2000} were discussed in the Introduction.

There are also several works developing SQP methods in model-based DFO \cite{Troltzsch2016,Hannanu2024}, although these do not provide any  convergence guarantees. 
A Byrd--Omojokun SQP approach (again without theoretical guarantees) is implemented in the COBYQA software \cite{Ragonneau2022}.

There are two main approaches for adapting model-based DFO to handle noisy objective information.
In the approach of STORM, stochastic problem information leads to accurate interpolation models and accurate sufficient decrease checks only with some (sufficiently high) probability.
The number of samples that must be averaged at any point depends on the required accuracy (tied to the current trust-region radius).
Convergence and worst-case complexity of this approach was first established for unconstrained problems in \cite{Chen2018} and \cite{Blanchet2019} respectively.
This approach has been extended to wider classes of noise models \cite{Cao2024}, and to SQP methods for equality- \cite{Fang2026complexity} and inequality-constrained \cite{fang2026} problems (where the constraints are assumed to be deterministic with available gradients).
These SQP methods are primarily considered in the machine learning context of stochastic gradient estimates, although the theory equally applies to the model-based DFO setting. Relatedly, there is a growing body of work considering linesearch-type SQP methods, again targeting the setting of stochastic gradients and deterministic constraints \cite{Berahas2021,Berahas2024,Curtis2024,Curtis2024complexity,ONeill2026},

In this work we follow instead the adaptive sampling approach to model-based DFO of \cite{Shashaani2018} described in the Introduction: the number of samples is not fixed \emph{a priori}, and, unlike in STORM, with suitable accuracy thresholds and under appropriate noise assumptions all objective estimates are eventually sufficiently accurate (almost surely).
Worst-case complexity of this approach was established in \cite{Ha04052025,Ha2025,shashaani2026sample}.

We also note that \cite{Na2025} extends the linesearch stochastic SQP approach to derivative-free models based on finite differencing with predetermined perturbation sizes, and \cite{Zhang2026} applies fixed-perturbation finite differencing in randomized subspaces to a similar algorithmic framework.
There are also adaptations of SQP  methods to handle the case of irreducible noise (i.e.~where noise does not decrease by taking more samples), such as rounding errors \cite{Oztoprak2023,Sun2024,Oztoprak2026}.

% \textbf{obviously we also need to cite our paper \cite{Felice2026}, and say we extend this to the inequality-constrained case}

The works closest to ours are \cite{Felice2026}, which the present paper extends from equality to inequality constraints, and \cite{fang2026}.
 The trust-region interior-point SQP method of \cite{fang2026} treats the same class of constraints in the STORM framework, where the models and the function estimates are sufficiently accurate with a fixed probability at each iteration. Here, by contrast, the estimates are eventually accurate with probability one, which allows deterministic-type arguments (following \cite{Byrd2000}) along individual sample paths and is what lets us prove that the slack variables remain bounded. The analysis of
 \cite{fang2026} uses bounds on the slack variables from above and away from zero \cite[Eq.~(4.1)]{fang2026}, the upper bound being a consequence of the bound assumed there on the scaled constraint Jacobian. Here the upper bound is proved (Lemma~\ref{lem: V bounded}); the lower bound remains an assumption (Assumption~\ref{as: ineq bounded R}), and Remark~\ref{rem: slack} discusses what it implies.

\section{Problem Setting and Preliminaries}\label{sec:prelim}

\subsection{Barrier reformulation and optimality conditions}\label{sec:barrier}

Let $\mathsf{A}(\bx):=\nabla\bc(\bx)\in\mbR^{\pE\times d}$ and $\mathsf{J}(\bx):=\nabla\bh(\bx)\in\mbR^{\pI\times d}$ be the constraint Jacobians and let
\begin{equation}\label{eq: lagrangian}
\mcL(\bx,\multE,\multI):=f(\bx)+\multE^\top\bc(\bx)+\multI^\top\bh(\bx)
\end{equation}
be the Lagrangian of \eqref{eq:stoch ineq opt prob}. A point $\bx^*$ is a first-order stationary point of \eqref{eq:stoch ineq opt prob} if there are multipliers $\multE^*\in\mbR^{\pE}$ and $\multI^*\in\mbR^{\pI}$ such that
\begin{subequations}\label{eq: true KKT}
\begin{align}
\nabla f(\bx^*)+\mathsf{A}(\bx^*)^\top\multE^*+\mathsf{J}(\bx^*)^\top\multI^*&=0,\label{eq: true KKT 1}\\
\bc(\bx^*)&=0,\label{eq: true KKT 2}\\
\bh(\bx^*)&\le0,\label{eq: true KKT 3}\\
\multI^*&\ge0,\label{eq: true KKT 4}\\
z^*_ih_i(\bx^*)&=0,\quad i=1,\dots,\pI.\label{eq: true KKT 5}
\end{align}
\end{subequations}
Following \cite{Byrd1999}, we introduce slack variables $\bv=(v_1,\dots,v_{\pI})>0$ and, for a barrier parameter $\theta>0$, the barrier problem
\begin{equation}\label{eq: barrier prob}
\begin{aligned}
\min_{\bx\in\mbR^d,\ \bv>0}\quad & f(\bx)-\theta\sum_{i=1}^{\pI}\ln v_i\\
\text{subject to}\quad & \bc(\bx)=0,\qquad \\ & \bh(\bx)+\bv=0.
\end{aligned}
\end{equation}
Its only constraints are equalities: the barrier term, together with a fraction-to-the-boundary rule in the algorithm, keeps the slacks positive. With $\sfU:=\mathrm{diag}(\bv)$, the first-order conditions of \eqref{eq: barrier prob} are
\begin{subequations}\label{eq: ineq KKT}
\begin{align}
\nabla f(\bx)+\mathsf{A}(\bx)^\top\multE+\mathsf{J}(\bx)^\top\multI&=0,\label{eq: ineq KKT 1}\\
\bc(\bx)&=0,\label{eq: ineq KKT 3}\\
\bh(\bx)+\bv&=0,\label{eq: ineq KKT 4}\\
\multI-\theta\sfU^{-1}\bone&=0,\label{eq: ineq KKT 2}
\end{align}
\end{subequations}
Since $\bv>0$, conditions \eqref{eq: ineq KKT 4}  and \eqref{eq: ineq KKT 2}  give $\bh(\bx)<0$, $\multI>0$ and $z_iv_i=\theta$ for every $i$. The system \eqref{eq: ineq KKT} is therefore \eqref{eq: true KKT} with the complementarity condition \eqref{eq: true KKT 5} relaxed to $-z_ih_i(\bx)=\theta$, and \eqref{eq: true KKT} is recovered as $\theta\downarrow0$.

\subsection{Assumptions on the problem}\label{sec:assumptions}

\begin{assumption}\label{as: ineq bounded functions}
There is an open convex set $\mcX\subseteq\mbR^d$ that, with probability one, contains $\{\bX_k+\bs:\|\bs\|\le\Delta_\mathrm{max}\}$ for every $k$, and on which the following hold.
\begin{enumerate}[label=(\alph*)]
\item The objective $f$ is continuously differentiable, $\nabla f$ is Lipschitz continuous with constant $\kLg$, and $f(\bx)\ge\fmin$ for all $\bx\in\mcX$.
\item The constraint functions $\bc$ and $\bh$ are continuously differentiable with Lipschitz continuous Jacobians $\sfA(\bx)=\nabla\bc(\bx)$ and $\sfJ(\bx)=\nabla\bh(\bx)$, so that there are constants $\kLc,\kLh>0$ with
\begin{gather*}
\|\bc(\bx+\bs)-\bc(\bx)-\sfA(\bx)\bs\|\le\tfrac12\kLc\|\bs\|^2
\quad\text{and}\\
\|\bh(\bx+\bs)-\bh(\bx)-\sfJ(\bx)\bs\|\le\tfrac12\kLh\|\bs\|^2
\end{gather*}
whenever $\bx,\bx+\bs\in\mcX$.
\item There are constants $\kug,\kuc,\kuh,\kuA,\kuJ>0$ such that $\|\nabla f(\bx)\|\le\kug$, $\|\bc(\bx)\|\le\kuc$, $\|\bh(\bx)\|\le\kuh$, $\|\sfA(\bx)\|\le\kuA$ and $\|\sfJ(\bx)\|\le\kuJ$ for all $\bx\in\mcX$.
\end{enumerate}
\end{assumption}
Assumption~\ref{as: ineq bounded functions} is the usual one for trust-region SQP and interior-point methods \cite{Byrd2000,Conn2000}. It holds with $\mcX=\mbR^d$ when the bounds in (c) are global, but it is stated on a set containing the iterates because global bounds would exclude, for instance, linear constraints and quadratic objectives. It contains no constraint qualification. Since the slacks are positive, the matrix $\sfAB_k$ of Section~\ref{sec:alg} has full row rank whenever $\sfA_k$ does, with no condition on $\sfJ_k$ and without requiring $\pE+\pI\le d$; the quantitative version that the analysis uses is Assumption~\ref{as: ineq bounded R}, which bounds the smallest singular value of $\sfAB_k$ away from zero. It implies the LICQ for the equality constraints (Remark~\ref{rem: slack}), which makes the multipliers in \eqref{eq: lag mult} well defined.
%\lrcomment{so don't we need $A_k$ to be full rank (which is LICQ for $c(x)$) then? Also need full rank in order to define Lagrange multipliers using (10), so $A_k A_k^T$ is invertible?} \sscomment{Right!}

\subsection{Function estimates and adaptive sampling}\label{sec:sampling}

For a point $\bx$ and i.i.d.\ replications $\bxi_1,\bxi_2,\dots$, the sample-average estimator of $f(\bx)$ and the sample standard deviation are
\[
\Fbar(\bx,n):=\frac1n\sum_{j=1}^nF(\bx,\bxi_j)
\quad \text{and}\quad 
\sighat(\bx,n):=\sqrt{\frac1{n-1}\sum_{j=1}^n\big(F(\bx,\bxi_j)-\Fbar(\bx,n)\big)^2}.
\]
At iteration $k$ the objective is estimated at the interpolation points $\bX_k^0=\bX_k,\bX_k^1,\dots,\bX_k^{2d}$ of Section~\ref{sec:model} and at the trial point $\bXs_k$, which we index by $i=\mathrm{s}$. The replications used at different points and in different iterations are independent. Instead of a fixed sample size, we use an adaptive one that is just large enough for the estimated standard error to fall below a multiple of $\Delta_k^2$: with constants $\stdmin,\kd>0$,
\begin{equation}\label{eq: adaptive sample}
N_k(\bx):=\min\left\{n\ge2:\ \frac{\max\big\{\stdmin,\ \sighat(\bx,n)\big\}}{\sqrt n}\le\kd\,\frac{\Delta_k^2}{\sqrt{\lambda_k}}\right\},
\end{equation}
where $\lambda_k:=\lambda_0(\ln(k+2))^{1+\epsilon_\lambda}$, for some $\lambda_0>0$ and $\epsilon_\lambda\in(0,1)$, is a deterministic sequence that inflates the sample size, and $\stdmin$ prevents the rule from stopping early because of an underestimated $\sighat(\bx,n)$ \cite{Shashaani2018}. To simplify notation we write
\[
N_k^i:=N_k(\bX_k^i),\qquad \Fbar_k^i:=\Fbar(\bX_k^i,N_k^i),\qquad f_k^i:=f(\bX_k^i),\qquad i\in\{0,1,\dots,2d,\mathrm{s}\},
\]
and $\Fbar_k:=\Fbar_k^0$, $f_k:=f_k^0$. In particular, the iterate is estimated anew at every iteration, with the sample size that the current radius requires.

\begin{assumption}\label{as: ineq tail}
There are constants $\sigma_f>0$ and $b_f\ge0$ such that, for all $\bx\in\mcX$ and all integers $q\ge2$,
\[
\mbE\big[|F(\bx,\bxi)-f(\bx)|^q\big]\le\frac{q!}{2}\,\sigma_f^2\,b_f^{\,q-2}.
\]
\end{assumption}
This Bernstein condition says that the noise is sub-exponential, uniformly in $\bx$; it allows unbounded noise \cite{Ha2025}. Assumptions~\ref{as: ineq bounded functions} and~\ref{as: ineq tail} are used throughout the analysis and are assumed to hold without further mention.

\begin{theorem}[{cf.\ \cite[Theorem~3.2]{Felice2026}}]\label{th: ineq function est accuracy}
Under Assumptions~\ref{as: ineq bounded functions} and~\ref{as: ineq tail}, for every $\kmfe>0$, every $\alpha\in\{0,1,2\}$ and every $i\in\{0,1,\dots,2d,\mathrm{s}\}$,
\begin{equation}
\mbP\Big(\big|\Fbar_k^i-f_k^i\big|>\kmfe\Delta_k^{\alpha}\quad\text{i.o.}\Big)=0 .
\end{equation}
\end{theorem}
\begin{proof}
Since $\Delta_k\le\Delta_\mathrm{max}$, it suffices to take $\alpha=2$; for $\alpha<2$, apply that case with $\kmfe\Delta_\mathrm{max}^{\alpha-2}$ in place of $\kmfe$. Fix $k$ and $i$. Given everything observed before the first replication at $\bX_k^i$, the point $\bX_k^i$ and the radius $\Delta_k$ are known and the replications at $\bX_k^i$ are i.i.d.\ with mean $f_k^i$; they satisfy the moment condition of Assumption~\ref{as: ineq tail} because $\bX_k^i\in\mcX$ by Assumption~\ref{as: ineq bounded functions}. Because $\max\{\stdmin,\sighat\}\ge\stdmin$, the rule \eqref{eq: adaptive sample} gives $N_k^i\ge n_k:=\stdmin^2\lambda_k/(\kd^2\Delta_k^4)$ whatever the observations. The sample size $N_k^i$ depends on the observations it averages, so we use a Bernstein inequality that holds simultaneously for all sample sizes $n\ge n_k$ \cite[Lemma~4.2]{dzahini2026sample}, applied with the smallest sample size $\lceil n_k\rceil$ and the threshold $\kmfe\Delta_k^2$, both of which are known before the first replication at $\bX_k^i$; under Assumption~\ref{as: ineq tail} it bounds the conditional probability of $\{|\Fbar_k^i-f_k^i|>\kmfe\Delta_k^2\}$ by
\[
2\exp\left(-\frac{n_k\,\kmfe^2\Delta_k^4}{2(\sigma_f^2+b_f\kmfe\Delta_k^2)}\right)\le2\exp(-c\lambda_k),
\qquad c:=\frac{\stdmin^2\kmfe^2}{2\kd^2(\sigma_f^2+b_f\kmfe\Delta_\mathrm{max}^2)}.
\]
This bound is deterministic, and it is summable in $k$ because $\lambda_k$ grows faster than $\ln k$. The Borel--Cantelli lemma completes the proof.
\qed
\end{proof}

Equivalently, for every $\kmfe>0$ and every $\alpha\in\{0,1,2\}$ there is an event of probability one on which a finite index $K$ exists such that $|\Fbar_k^i-f_k^i|\le \kmfe\Delta_k^{\alpha}$ for all $k\ge K$ and all $i\in\{0,1,\dots,2d,\mathrm{s}\}$. The index $K$ depends on the sample path and on $\kmfe$ and $\alpha$; the beginning of Section~\ref{sec:conv} states how it is used in the proofs.

\subsection{The model construction and model quality}\label{sec:model}
At each iteration we build an approximate model of the objective using Taylor expansion and the estimate $\Fbar_k=\Fbar_k^0$ at the iterate,
\begin{equation}\label{eq: Q model}
   f(\bx) \approx Q_k(\bx) := \bar F_k + \bG_k^\top (\bx - \bX_k) + \frac{1}{2}(\bx - \bX_k)^\top \sfH_k (\bx - \bX_k),
\end{equation}
where $\bG_k:= \nabla Q_k(\bX_k) \approx \nabla f(\bX_k)$ and $\sfH_k \approx \nabla_{xx} \mcL(\bX_k, \MultE_k, \multI_k)$ is a stochastic approximation of the Hessian of the Lagrangian \eqref{eq: lagrangian}. We define the approximate Lagrange multipliers at iteration $k$ as
\begin{equation}\label{eq: lag mult}
    \MultE_k = - [\sfA_k\sfA_k^\top]^{-1}\sfA_k(\bG_k+ \theta_k \sfJ_k^\top\sfU_k^{-1} \bone) \quad \text{and} \quad  \multI_k = \theta_k \sfU_k^{-1} \bone,
\end{equation}
where the approximated multiplier corresponding to the equality constraints, $\MultE_k$ is the stochastic (due to the $\bG_k$ term) counterpart of 
\[
\multE_k := - [\sfA_k\sfA_k^\top]^{-1}\sfA_k(\nabla f_k+ \theta_k \sfJ_k^\top\sfU_k^{-1} \bone)
\]
for current barrier parameter $\theta_k$ and constraint Jacobians $\sfA_k := \nabla \bc(\bX_k)$  and $\sfJ_k := \nabla \bh(\bX_k)$, and with $\sfU_k:=\mathrm{diag}(\bV_k)$. Following \cite{fang2026}, these multipliers satisfy \eqref{eq: ineq KKT 2} exactly, and $\MultE_k$ solves the least-squares problem
\[
\MultE_k = {\arg \min}_{\multE} \| \bG_k + \sfA_k^\top \multE+ \sfJ_k^\top \multI_k\|^2, 
\]
so that it comes as close as possible to satisfying \eqref{eq: ineq KKT 1} with $\bG_k$ in place of $\nabla f(\bX_k)$.

To determine $\bG_k$ and $\sfH_k$ we follow \cite{Ha04052025} and use $2d$ interpolation points along the coordinate directions, at distance $\Delta_k$ from the iterate $\bX_k^0:=\bX_k$:
\[
\bX_k^i := \bX_k^0 + \Delta_k\be^i \quad\text{and}\quad \bX_k^{d+i} := \bX_k^0 -\Delta_k\be^i,\qquad i = 1, \dots, d,
\]
where $\be^1, \dots, \be^d$ is the standard basis of $\mbR^d$. Let $\bbeta=(\beta_0,\beta_1,\dots,\beta_{2d})$ collect the coefficients of the quadratic with diagonal Hessian that interpolates the estimates $\Fbar_k^0,\dots,\Fbar_k^{2d}$ at these points (we do not index $\bbeta$ by $k$), that is,
\[
\beta_0=\Fbar_k^0,\qquad \beta_i=\frac{\Fbar_k^i-\Fbar_k^{d+i}}{2\Delta_k},\qquad \beta_{d+i}=\frac{\Fbar_k^i-2\Fbar_k^0+\Fbar_k^{d+i}}{\Delta_k^2},\qquad i=1,\dots,d.
\]
We then set $\bG_k := (\beta_1,\dots,\beta_d)$ and 
\begin{equation}\label{eq: G and H}
 \sfH_k := \mathrm{diag}(\beta_{d+1},\dots,\beta_{2d}) + \sum_{i=1}^{\pE} Y_{k,i}\,[\nabla^2 \bc_k]_i + \sum_{i=1}^{\pI} z_{k,i}\,[\nabla^2 \bh_k]_i .
\end{equation}

Theorem~\ref{th: ineq function est accuracy} bounds the estimation error in the function values at the evaluated points, and Theorem~\ref{th: ineq grad est accuracy} below the resulting error in the model gradient, by a power of $\Delta_k$; the error at points of the trust region that are not sampled is bounded in Lemma~\ref{lem: model accuracy}. We assume that the approximate Hessian of the Lagrangian is bounded.

\begin{assumption}\label{as: ineq bounded H}
    There exists a constant $\kuH>0$ such that $\|\sfH_k \| \leq \kuH$ for all $k$.
\end{assumption}

\begin{theorem}[{cf.\ \cite[Theorem~3.3]{Felice2026}}]\label{th: ineq grad est accuracy}
    Suppose Assumption~\ref{as: ineq bounded H} holds and let $Q_k$ be the stochastic quadratic model of $f$ with diagonal Hessian as defined in \eqref{eq: Q model} on 
   $
    \left \{ \bX_k + \bs : \bs \in \mbR^d, \|\bs\| \leq \Delta_k\right \}.
    $ 
    Then, given $\kmfe>0$ (as defined in Theorem~\ref{th: ineq function est accuracy}) the constant 
    \[
    \kmge := \sqrt{\frac{d}{2}}\left( \frac{\kLg + \kuH}{2}+ 2\kmfe\right )
    \]
    satisfies
    \begin{equation}
        \mbP \left (\|\nabla Q_k(\bX_k) - \nabla f(\bX_k)\| > \kmge \Delta_k \quad \text{i.o } \right) = 0. 
    \end{equation}
\end{theorem}

The model is built from the estimates at the interpolation points only, but the two theorems above also control its error everywhere in the trust region.
\begin{lemma}\label{lem: model accuracy}
Suppose Assumption~\ref{as: ineq bounded H} holds, and let $\kmfe>0$ and $\kmge$ be as in Theorem~\ref{th: ineq grad est accuracy}. Then the constant
$
\kflm:=\kmfe+\kmge+\tfrac12(\kLg+\kuH)
$ 
satisfies
\[
\mbP\Big(\sup_{\|\bs\|\le\Delta_k}\big|f(\bX_k+\bs)-Q_k(\bX_k+\bs)\big|>\kflm\Delta_k^2\quad\text{i.o.}\Big)=0 .
\]
\end{lemma}
\begin{proof}
By Theorem~\ref{th: ineq function est accuracy} with $\alpha=2$ and $i=0$ and by Theorem~\ref{th: ineq grad est accuracy}, with probability one there is a finite index $K$ such that $|\Fbar_k-f_k|\le\kmfe\Delta_k^2$ and $\|\bG_k-\nabla f_k\|\le\kmge\Delta_k$ for all $k\ge K$. For such $k$ and any $\bs$ with $\|\bs\|\le\Delta_k$, the definition \eqref{eq: Q model} of $Q_k$ gives
\begin{align*}
f(\bX_k+\bs)-Q_k(\bX_k+\bs)={}&(f_k-\Fbar_k)+(\nabla f_k-\bG_k)^\top\bs\\
&+\big(f(\bX_k+\bs)-f_k-\nabla f_k^\top\bs\big)-\tfrac12\bs^\top\sfH_k\bs .
\end{align*}
The third term is at most $\frac12\kLg\|\bs\|^2$ in absolute value, because $\nabla f$ is Lipschitz continuous on the convex set $\mcX$ (Assumption~\ref{as: ineq bounded functions}), and the last term is at most $\frac12\kuH\|\bs\|^2$ by Assumption~\ref{as: ineq bounded H}. Hence $|f(\bX_k+\bs)-Q_k(\bX_k+\bs)|\le\big(\kmfe+\kmge+\frac12(\kLg+\kuH)\big)\Delta_k^2$.
\qed
\end{proof}
Because the interpolation set and the model are explicit here, this bound needs neither a deterministic counterpart of $Q_k$ nor an assumption on the poisedness of the interpolation set, in contrast with the general setting of \cite[Section~3]{Felice2026}, although such an extension is also possible here.

\section{Algorithm}\label{sec:alg} 
At each iteration we find a step $\bS_k := (\bSx_k; \bSv_k)$ by approximately solving the trust-region subproblem that minimizes the local quadratic model of the barrier problem \eqref{eq: barrier prob}
\begin{subequations}
\begin{align}
  (\bSx_k; \bSv_k) :=\:  &\argmin_{\bsx \in \mbR^d, \bsv \in \mbR^{\pI}} \bG_k^\top \bsx - \theta_k \bone^\top \sfU_k^{-1} \bsv + \frac{1}{2}(\bsx)^\top \sfH_k \bsx + \frac{1}{2}\theta_k (\bsv)^\top \sfU_k^{-2} \bsv,\\
   \text{s.t.} \quad & \bc_k + \sfA_k \bsx = 0 ,\label{eq: eq feas}\\
   & \bh_k +\bV_k + \sfJ_k\bsx + \bsv = 0, \label{eq: ineq feas}\\
   &\left \| \begin{pmatrix}
       \bsx \\ \sfU_k^{-1}\bsv
   \end{pmatrix}\right  \| \leq \Delta_k,   \label{eq: tr constraint}\\
   & \bV_k + \bsv \geq (1-\ab) \bV_k, \label{eq: ftb 1}
\end{align}
\end{subequations}
for some $\ab \in (0,1)$. On a successful iteration (success defined later) $\bX_{k+1} = \bX_k+\bSx_k$ and $\bV_{k+1} = \bV_k + \bSv_k$. \eqref{eq: eq feas} and \eqref{eq: ineq feas} ensure that the linearized constraints remain feasible after taking a step $\bs$ and \eqref{eq: tr constraint} ensures that the step in the decision space $\bsx$ remains within the trust-region $\Delta_k$ and that the \textit{relative} change in the slack variable (i.e., $[\bsv]_i/[\bV_k]_i$ for each $i = 1, \dots, \pI$) lies within $\Delta_k$. We call \eqref{eq: ftb 1} the \textit{fraction to the boundary} constraint, which ensures that $\bsv$ remains strictly positive by enforcing that $\bsv \geq -\ab \bV_k$. That is, the slack can only decrease by a fraction of its current value. 
 
For convenience we denote the rescaled trial step as $\btilS_k: = (\bSx_k; \btilSv_k)=(\bSx_k; \sfU_k^{-1} \bSv_k)$. The above can then be more compactly written as
\begin{align*}
    \btilS_k = \argmin_{\tilde \bs \in \mbR^{d+\pI}}& (\bGB_k)^\top \tilde \bs + \frac{1}{2} \tilde \bs^\top \sfHB_k \tilde \bs\\
    \text{s.t.} \quad & \bcB_k + \sfAB_k \tilde \bs = 0, \notag\\
    & \|\tilde \bs \| \leq \Delta_k \notag\\
    & \btilsv \geq -\ab \bone, 
\end{align*}
where 
\[
\bGB_k : = ( \bG_k; - \theta_k \bone), \quad \bcB_k := ( \bc_k; \bh_k + \bV_k), \quad \sfHB_k := \begin{bmatrix}
    \sfH_k && 0 \\ 0 && \theta_k \mathsf{I}
\end{bmatrix},\quad 
\sfAB_k:=\begin{bmatrix}
    \sfA_k && 0 \\ \sfJ_k && \sfU_k \end{bmatrix}
\] 
with $\bone \in \mbR^{\pI}$. By Assumption~\ref{as: ineq bounded H} and $\theta_k\le\theta_0$, the Hessian $\sfHB_k$ of this scaled model satisfies $\|\sfHB_k \| \leq \kuHB:= \kuH + \theta_0$ for all $k$. The deterministic counterpart of $\bGB_k$ (if we knew the true gradient) is $\bgB_k:= (\nabla f_k; -\theta_k \bone)$. 

Using the Byrd-Omojokun approach we first improve the linearized feasibility by finding the normal step $\bsn_k := (\bsnx_k; \bsnv_k)$ (which is determined by the iterate and is therefore written in lower case) by approximately solving the normal model $\mn_k$:
\begin{subequations}\label{eq: rescaled normal step}
\begin{align}
    \bsn_k= \argmin_{\bsn = (\bsnx; \bsnv)\in \mbR^{d+\pI}}&\left \{ \mn_k(\bsn):= \| \bcB_k + \sfAB_k \bsn \|\right\}\\
    \text{s.t.}\quad \quad \quad& \| \bsn\| \leq a^\mathrm{n} \Delta_k\label{eq:normal tr}\\
    & \bsnv \geq -a^\mathrm{n} \ab \bone, \label{eq: normal ftb}
\end{align}
\end{subequations}
for some $\an \in (0,1)$. 

We then improve the barrier objective by finding the tangent step, $\bSt_k : = (\bStx_k; \bStv_k)$, by approximately solving the tangent model $\Mt_k$:
\begin{subequations} \label{eq: rescaled tangent step}
\begin{align}
    \bSt_k  :=  \argmin_{\bst=(\tilde{\bs}^{\mathrm{t}x};\bstv)\in \mbR^{d+\pI}} &\left \{\Mt_k(\bst) := (\bGB_k + \sfHB_k \bsn_k)^\top \bst + \frac{1}{2}\bsttop \sfHB_k \bst \right \}\\
    \text{s.t.} \quad & \sfAB_k \bst = 0,\label{eq: tan prob lin const}\\
    &\| \bst \| \leq a^\mathrm{t} \Delta_k, \\
    & \bstv\geq - \ab \bone -\bsnv_k, \label{eq: tangent ftb}
\end{align}
\end{subequations}
for some $\atg \in (0,1)$ with $\an + \atg \leq 1$.  Note that  in \eqref{eq: normal ftb} we restrict the fraction to the boundary constraint to only consume a portion of the allowable boundary w.r.t $\an$, while in \eqref{eq: tangent ftb} we allow the step to consume the remaining boundary left over after the normal step $\bsnv_k$ has been taken. After solving the normal and tangent problem, we set $\btilS_k=\bsn_k+\bSt_k$, recover $\bS_k=(\bSx_k;\bSv_k)=(\btilSx_k;\sfU_k\btilSv_k)$, and obtain the candidate $\bXs_k = \bX_k + \bSx_k$ with slack $\bV_k^{\mathrm{s}}=\bV_k+\bSv_k$.

%% Merit and Criticality %%

\subsection{Merit Function and Criticality}
To evaluate the quality of a given solution $(\bx, \bv)$ at iteration $k$, we define the $\ell_2$ merit function for \eqref{eq: barrier prob} by
\begin{equation}
    \Phi_k (\bx, \bv, \varsigma, \theta) := \Fbar(\bx,N_k(\bx)) - \theta \sum_{i=1}^{\pI} \ln v_i + \varsigma \| (\bc(\bx); \bh(\bx) + \bv)\|,
\end{equation}
for a given penalty parameter $\varsigma$ and barrier parameter $\theta$. We model the merit function at iteration $k$ after taking a scaled step $\tilde \bs$ by
\begin{equation}
    M_k(\tilde \bs) := \bar F_k + (\bGB_k)^\top \tilde \bs + \frac{1}{2}\tilde \bs^\top \sfHB_k \tilde \bs -\theta_k\sum_{i=1}^{\pI} \ln V_{k,i}+ \varsigma_k \| \bcB_k + \sfAB_k \tilde \bs \|,
\end{equation}
for current parameters $\varsigma_k$ and $\theta_k$. Let $\Mq_k := M_k(\bm{0})$ and $\Ms_k := M_k(\btilS_k)$. To ensure sufficient reduction in our merit model we enforce
\begin{equation}\label{eq: byrd simga update}
\Mq_k - \Ms_k \geq \ap\varsigma_k (\mnq_k - \mnn_k),
\end{equation}
for a user parameter $\ap \in (0,1)$ (p for penalty). To satisfy this requirement we determine the appropriate value for $\varsigma_k$ by the following: first we define the barrier model 
\[
\mba_k(\btilsv):=  - \theta_k \bone^\top \btilsv + \frac{1}{2} \theta_k \|\btilsv\|^2-\theta_k \sum_{i=1}^{\pI}  \ln V_{k,i},
\]
and can then write the merit model as 
\begin{equation}\label{eq: barrier model}
    M_k(\tilde \bs) = Q_k(\bX_k+\btilsx) + \mba_k(\btilsv) + \varsigma_k \|\bcB_k + \sfAB_k\tilde \bs\|,
\end{equation}
and for $\btilS_k=\bsn_k+\bSt_k$ with $\bsn_k = (\bsnx_k; \bsnv_k)$ we can decompose by the normal and tangent step
\[
M_k(\btilS_k) = Q_k(\bX_k+\bsnx_k) + \mba_k(\bsnv_k) + \Mt_k(\bSt_k) + \varsigma_k \|\bcB_k + \sfAB_k\btilS_k\|.
\]
Let $\Qq_k:= Q_k(\bX_k)$, $\Qn_k:= Q_k(\bX_k + \bsnx_k)$, $\mbaq_k:= \mba_k(\bm{0})$ and $\mban_k:= \mba_k(\bsnv_k)$ and note that
we can write the merit reduction as
\begin{equation}\label{eq: merit decomp}
\Mq_k - \Ms_k =  ( \Qq_k - \Qn_k)+ (\mbaq_k - \mban_k) + (\Mtq_k - \Mtt_k) + \varsigma_k (\mnq_k - \mnn_k). 
\end{equation}
If $\mnq_k - \mnn_k > 0$, we can ensure \eqref{eq: byrd simga update} is satisfied by defining
\[
\sigmac_k :=\max \left \{ \sigmab_k, -\frac{( \Qq_k - \Qn_k)+ (\mbaq_k - \mban_k) + (\Mtq_k - \Mtt_k)}{(1-\ap) (\mnq_k - \mnn_k)} \right\},
\]
with $\sigmab_k \in [0,\sigmaxb]$, where $\sigmab_k$ prevents a long chain of minuscule increases in $\sigmac_k$ and $\sigmaxb >0$ is a user-defined parameter.
In our algorithm we set $\sigmab_k = \min \{ \| (\MultE_k; \multI_k)\|, \sigmaxb \}$, as suggested in \cite{Conn2000}. We then set the penalty parameter as follows:
\begin{equation}\label{eq: ineq sig update}
    \varsigma_k = \begin{cases}
        \max\{ \sigmac_k, \tau_1\varsigma_{k-1}, \varsigma_{k-1} + \tau_2\}, \quad &\text{if} \quad \varsigma_{k-1} < \sigmac_k,\\
        \varsigma_{k-1}, &\text{o.w.}
    \end{cases},
\end{equation}
where $\tau_1 \geq 1$ and $\tau_2 \geq 0$ (with $\max\{\tau_1-1,\tau_2\} > 0$, so that every increase of the penalty parameter is bounded away from zero) are user-defined parameters that control by how much $\varsigma_{k-1}$ is increased. In the case where $\mnq_k - \mnn_k=0 $, this implies $\bsn_k = 0$ and therefore any value of $\varsigma_k$ will satisfy \eqref{eq: byrd simga update}, so we set $\varsigma_k = \varsigma_{k-1}$.

To assess how well our trust-region subproblem approximates \eqref{eq: barrier prob}, we define the improvement ratio
\begin{equation}\label{eq: tr ratio}
    \rho_k : = \frac{\Phiq_k(\varsigma_k, \theta_k )- \Phis_k (\varsigma_k, \theta_k)}{ \Mq_k - \Ms_k  },
\end{equation}
where $\Phiq_k(\varsigma_k, \theta_k) := \Phi_k(\bX_k, \bV_k, \varsigma_k, \theta_k)$ and $\Phis_k(\varsigma_k, \theta_k) := \Phi_k(\bX_k + \bSx_k, \bV_k + \bSv_k, \varsigma_k, \theta_k)$.

We also define the following stationary measure
\begin{equation}\label{eq: crit}
    \pi_k := \| (\sfABN_k)^\top \bGB_k \| + \|\bcB_k\|,
\end{equation}
where the columns of $\sfABN_k\in\mbR^{(d+\pI)\times(d-\pE)}$ form an orthonormal basis of the null space of $\sfAB_k$ (Assumption~\ref{as: ortho Z}). This is the measure $\|\bc_k\|+\|(\mathsf{A}^{\mathrm{N}}_k)^\top\bG_k\|$ of \cite{Felice2026}, written for the barrier subproblem. Since $\sfABN_k(\sfABN_k)^\top=\sfI-(\sfAB_k)^\top[\sfAB_k(\sfAB_k)^\top]^{-1}\sfAB_k$ is the orthogonal projector onto that null space, $\|(\sfABN_k)^\top\bGB_k\|$ is the norm of the projection of $\bGB_k$ onto it and does not depend on the choice of the basis. Thus this term represents the gradient of \eqref{eq: barrier prob} restricted to the directions which do not impact the linearized feasibility at $\bX_k$. For user-defined parameters $\mu>0$ and $0 < \eta_1 \leq \eta_2 <1$, iteration $k$ is \textit{successful} if
\begin{equation}\label{eq: successful}
\pi_k \geq \mu \Delta_k \quad \text{and} \quad \rho_k \geq \eta_1,
\end{equation}
and we then set $\bX_{k+1} = \bXs_k$ and $\bV_{k+1}=\bV_k^{\mathrm{s}}$; otherwise it is \textit{unsuccessful} and the iterate is kept. The first condition in \eqref{eq: successful} is a criticality test. The trust-region radius is managed with user-defined parameters $0<\trdec<1\le\trinc$ and a maximum radius $\Delta_\mathrm{max}$: we set $\Delta_{k+1}=\min\{\trinc\Delta_k,\Delta_\mathrm{max}\}$ if the iteration is \textit{very successful}, that is, successful with $\rho_k\ge\eta_2$; $\Delta_{k+1}=\Delta_k$ if it is successful but not very successful; and $\Delta_{k+1}=\trdec\Delta_k$ if it is unsuccessful. Finally, the barrier parameter is driven to zero by $\theta_{k+1}=\ad\theta_k$ with a user parameter $\ad\in(0,1)$. This results in the following Algorithm~\ref{alg: sqp}.

\begin{algorithm}
\caption{C-ASTRO-DF for Inequalities} \label{alg: sqp}
\textbf{Inputs:} Initial point $(\bx_0,\bv_0)  \in \mbR^{d  +\pI}$, initial trust region radius $\Delta_0 >0$, initial penalty parameter $\varsigma_0 >0$, initial barrier parameter $\theta_0$ and sequence of penalty update thresholds $\{ \sigmab_k\}$.\\
\textbf{Parameters:} $0 < \eta_1 \leq\eta_2 <1$, $0 < \trdec < 1 \leq \trinc$, $\an, \atg, \ap, \ad \in (0,1)$, $\tau_1 \geq 1$, $\tau_2 \geq 0$ (with $\max\{\tau_1-1,\tau_2\} > 0$), $\mu>0$, $\sigmaxb>0$, and $\Delta_\mathrm{max} > \Delta_0$. 
    \begin{algorithmic}[1]
        \FOR{$k = 0,1,2, \dots$}
            \STATE Build the fully linear model $Q_k$ \eqref{eq: Q model} using the $N_k^i$ replications determined in \eqref{eq: adaptive sample} at each interpolation point $\{\bX_k^i\}_{i=0,1, \dots, 2d}$ to obtain $\bar F_k^i$.
            \STATE Compute rescaled normal step $\bsn_k$ \eqref{eq: rescaled normal step}.
            \STATE Compute rescaled tangent step $\bSt_k$ \eqref{eq: rescaled tangent step}. 
            \STATE Set $\btilS_k=\bsn_k + \bSt_k$, $\bS_k =(\bSx_k; \bSv_k) =(\btilSx_k;\sfU_k\btilSv_k)$, $\bXs_k=\bX_k+ \bSx_k $ and $\bV_k^\mathrm{s} =\bV_k + \bSv_k$.
            \STATE Set $\varsigma_k$ by \eqref{eq: ineq sig update}.\label{alg line: update nu}
            \STATE Evaluate $\bc_k^{\mathrm{s}}$ and $\bh_k^{\mathrm{s}}$ and simulate $N_k^{\mathrm{s}}$ i.i.d.\ replications at $\bXs_k$ to obtain $\Fbar_k^{\mathrm{s}}$ and compute $\rho_k$ \eqref{eq: tr ratio}  and $\pi_k$ \eqref{eq: crit}.
            \IF{$\rho_k \geq \eta_1$ and $\pi_k \geq \mu \Delta_k$ (successful)} \label{alg line: crit}
            \STATE Set $\bX_{k+1}= \bXs_k$, $\bV_{k+1} = \bV_k^\mathrm{s}$ 
            \IF{$\rho_k \ge \eta_2$ (very successful)}
            \STATE $\Delta_{k+1} = \min \{ \trinc \Delta_k, \Delta_\mathrm{max}\}$
            \ELSE
            \STATE $\Delta_{k+1} = \Delta_k$
            \ENDIF
            \ELSE 
            \STATE Set $\bX_{k+1} = \bX_k$, $\bV_{k+1} = \bV_k$ and $\Delta_{k+1} = \trdec \Delta_k$.   \label{alg line: reduce tr}    
            \ENDIF
        \STATE Update barrier parameter $\theta_{k+1} = \ad \theta_k$.
        \ENDFOR
    \end{algorithmic}
\end{algorithm}

\subsection{Model Accuracy} \label{sec_model_accuracy}

%\lrcomment{Can some of this section cut, in light of the new Section 3.4?}\sscomment{done}
The trust-region ratio \eqref{eq: tr ratio} compares the estimated merit function at the trial point with its model. Lemma~\ref{lem: model accuracy} controls the objective part of their difference; the next lemma adds the linearization error of the constraints and the error of the quadratic model of the barrier term. 

\begin{lemma}[{cf.\ \cite[Lemma~4.1]{Felice2026}}]\label{lem: wsc lemma 1}
   Suppose Assumption~\ref{as: ineq bounded H} holds.  
   %Assumptions~\ref{as: bounded lagrage mult}, \ref{as: ineq bounded B} and \ref{as: ineq poised} hold.} 
   Then for any $\| \btilS_k \| \leq \Delta_k$,
    \begin{equation}
        \mathbb{P} ( | \Phis_k - \Ms_k | > \ke (1+ \varsigma_k ) \Delta^2_k \quad \text{i.o.}) = 0,
    \end{equation}
    where 
    % \[
    % \ke := \max \left \{ \kmfe + \kflm +(2d+1)\lammax \kmfe + \frac{1}{2} (\kuBL + \kuHL) \ssedit{{}+{}} \left (\frac{1}{1-\ab}+ \frac{1}{2} \right ) \theta_0, \frac{1}{2}(\kLc + \kLh)\right \}.
    % \]
     $
    \ke := \max \left \{ \kmfe + \kflm +{} \left (\frac{1}{1-\ab}+ \frac{1}{2} \right ) \theta_0, \frac{1}{2}(\kLc + \kLh)\right \},
    $ 
    with $\kflm$ from Lemma~\ref{lem: model accuracy}.
\end{lemma}
The proof is given in Appendix~\appB.

\subsection{Null-Space Decomposition and Cauchy Bounds}

% \lrcomment{NF to remove derivation of Cauchy assumptions to save space, as discussed (and just say ``this assumption can be achieved via...'' similar to WSC paper), keeping definitions/assumptions of relevant quantities that are needed later}\nfcomment{done}

To derive a lower-bound on the improvement of our normal model, we strengthen our trust-region bound in \eqref{eq:normal tr} to 
\begin{align}\label{eq: strong normal tr}
  \| \bsn\| \leq  \hatdeln_k:=\min (\an\Delta_k, \an\ab),  
\end{align}
since $\| \bsn_k\| \leq \an\ab$ implies $[\bsnv_k]_i\geq -\an \ab$ for $i = 1, \dots,\pI$ (given that we use the $\ell_2$ norm). Thus we can drop \eqref{eq: normal ftb} and obtain the unconstrained trust-region problem
\begin{align}\label{eq: cauchy normal prob}
\min_{\bsn \in \mbR^{d+\pI}} &\| \bcB_k + \sfAB_k \bsn \|\\
    \text{s.t.} \quad &\| \bsn\| \leq\hatdeln_k\notag,
\end{align}
whose solution is guaranteed to be feasible for \eqref{eq: rescaled normal step}. For ease of notation define $\mnq_k:=\mn_k(\bm{0})$ and $\mnn_k := \mn_k(\bsn_k)$. We then impose the following assumption on the lower-bound in the improvement of our normal model. 
\begin{assumption}\label{as: ineq norm cauchy}
    At each iteration $k$, the rescaled normal step $\bsn_k$ satisfies, with constant $\kncr\in (0,1)$,
    \[
    \mnq_k - \mnn_k \geq \frac{\kncr\| (\sfAB_k)^\top \bcB_k \| }{2\|\bcB_k\|}\min \left \{ \an \Delta_k, \an \ab, \frac{\| (\sfAB_k)^\top \bcB_k \|}{\| \sfAB_k \|^2}\right \}.
    \]
\end{assumption}
Appendix~\appA{} shows that the Cauchy step of \eqref{eq: cauchy normal prob} satisfies this inequality with $\kncr=1$, following \cite{Byrd2000}; the assumption therefore holds for any step that achieves a fraction $\kncr$ of the Cauchy decrease.

We next derive a lower-bound in the improvement on our tangent model by introducing the following parametrization. Recall from \eqref{eq: crit} that  $\sfABN_k$ is a matrix whose columns form an orthonormal basis for the null-space of $\sfAB_k$ so $\sfAB_k \sfABN_k =0$ and $(\sfABN_k)^\top \sfABN_k = \mathsf{I}$, where $\mathsf{I}$ is the identity matrix. Formally,
\begin{assumption}\label{as: ortho Z}
    At each iteration $k$, the matrix $\sfABN_k$ has orthonormal columns spanning $\mathrm{Null}(\sfAB_k)$, i.e. $\sfAB_k\sfABN_k = 0$, $(\sfABN_k)^\top \sfABN_k = \mathsf{I}$, and $\|\sfABN_k\| = 1$. 
\end{assumption}
Since we require that $\sfAB_k \bSt_k = 0$ \eqref{eq: tan prob lin const}, we can define the tangent step in the null-space of $\sfAB_k$,$\bStN_k$, by 
\[
\bSt_k = \sfABN_k \bStN_k,
\]
which ensures that \eqref{eq: tan prob lin const} is always satisfied and $\|\bSt_k\| =  \|\bStN_k\|$.  As with the normal problem, we strengthen the trust-region constraint to 
\begin{equation}\label{eq: tan hat del}
\|\bstN\| \leq \hatdelt_k := \min \{ \atg \Delta_k, \atg\ab\}.
\end{equation}
Since $\bsnv_k \geq -\an \ab \bone$ by \eqref{eq: normal ftb} and $\atg \leq 1-\an$, the bound \eqref{eq: tan hat del} gives $\bstv \geq -\atg\ab\bone \geq -(1-\an)\ab\bone\geq -\ab \bone - \bsnv_k$, so \eqref{eq: tangent ftb} is satisfied. Thus we can construct the unconstrained trust region subproblem for the tangent step as
\begin{subequations}\label{eq: tangent cauchy prob}
\begin{align}
    \min_{\bstN\in \mbR^{d-\pE} }& (\bGBN_k)^\top \bstN + \frac{1}{2}\left ( \bstN\right)^\top   \sfHBN_k \bstN  \\
    \text{s.t.} \quad &\| \bstN\| \leq \hatdelt_k,
\end{align}
\end{subequations}
where $\bGBN_k : = (\sfABN_k)^\top(\bGB_k + \sfHB_k \bsn_k)$ and $\sfHBN_k := (\sfABN_k)^\top \sfHB_k \sfABN_k $, whose objective is equal to the objective of \eqref{eq: rescaled tangent step}, for which the solution will also be feasible. Let $\Mtq_k:= \Mt_k(\bm{0})$ and $\Mtt_k:= \Mt_k(\bSt_k)$. We then impose the following assumption on the reduction of our tangent model, requiring that we achieve at least a fraction of a Cauchy reduction.
\begin{assumption}\label{as: ineq tan cauchy}
    The rescaled tangent step $\bSt_k$ satisfies, with constant $\ktcr \in (0,1)$
    \[
    \Mtq_k - \Mtt_k \geq \frac{\ktcr}{2} \| \bGBN_k \| \min \left \{ \atg\Delta_k, \atg\ab , \frac{\| \bGBN_k\|}{\| \sfHBN_k\|} \right \}.
    \]
\end{assumption}
Appendix~\appA{} shows that the Cauchy step of \eqref{eq: tangent cauchy prob} satisfies this inequality with $\ktcr=1$ (see also \cite{fang2026}).

\section{Convergence Analysis}\label{sec:conv}

The analysis has four steps. First, for all sufficiently large $k$, the estimated merit function at the trial point and its model differ by a multiple of $\Delta_k^2$ (Lemma~\ref{lem: wsc lemma 1}). Second, at successful iterations the model predicts a decrease of at least a constant times $\Delta_k^2$, and the constant does not depend on the size of the slacks: when a slack is large, the normal step alone produces this decrease (Lemma~\ref{lem: bound mn large V}), and otherwise the composite-step argument of the equality-constrained case applies (Lemma~\ref{lem: bound M successful small V}). Third, since the error committed when the incumbent is estimated anew is a small fraction of this decrease, a scaled merit function is non-increasing over successful iterations up to terms that telescope, and this bounds the slacks (Lemma~\ref{lem: V bounded}). Fourth, bounded slacks give a uniform bound on $\sfAB_k$ (Corollary~\ref{cor: bounded R}); the penalty parameter is then eventually constant (Lemma~\ref{cor: wsc cor 1}), the trust-region radius converges to zero (Lemma~\ref{lem: wsc lemma 7}), a radius that is small relative to the criticality measure forces a very successful iteration (Lemma~\ref{lem: wsc lemma 8}), and the main result follows (Theorem~\ref{th: main}).

\vspace{-1em}\paragraph{Sample paths, the index $K$, and constants.} All random quantities are defined on a common probability space with sample space $\Omega$. For a result of the form $\mbP(E_k\ \text{i.o.})=0$ we call the event $\{E_k\ \text{i.o.}\}$ its \emph{null set}; for a result that holds with probability one, the null set is the event on which it fails. For every sample path $\omega$ outside the null set of a result of the first kind there is a finite index beyond which $E_k$ does not occur. A proof below fixes $\omega$ outside the null sets of the results it invokes and writes $K$ for an index beyond which all the invoked bounds hold. Thus $K$ depends on $\omega$, is finite with probability one, and is redefined in each proof; showing, for every such $\omega$, that an event $E_k$ does not occur for $k\ge K$ proves that $\mbP(E_k\ \text{i.o.})=0$. Constants denoted by $\kappa$ with a subscript are deterministic, whereas quantities denoted by $C$ with a subscript depend on $\omega$ and are finite with probability one. Finally, the constant $\kmfe>0$ is fixed throughout: it determines $\kmge$ in Theorem~\ref{th: ineq grad est accuracy} and enters the constants of the lemmas below. Where Theorem~\ref{th: ineq function est accuracy} is needed with a different constant, we say so.

Our first task is to show that the sequence of slack variables $\{ \bV_k\}_{k=0}^\infty$ is bounded, which the deterministic theory obtains by summing the merit decrease \cite{Byrd2000}.

\subsection{Bounded Slack Variables}
 We first show that the merit reduction on successful iterations is bounded below regardless of the boundedness of $\bV_k$ eventually for $k$ large enough. 

\begin{lemma}\label{lem: bound mn large V}
   Suppose Assumptions~\ref{as: ineq bounded H} and \ref{as: ineq norm cauchy} hold. Then there exist constants $\kbV,\kmlv>0$ such that for every iteration $k$ satisfying 
    \[
    \|\bV_k\|_\infty > \kbV:= \max \left\{ 2\kuh, \kuc+ \kuh, \sqrt{\kuA^2 + \kuJ^2}\right \},
    \]
    we have 
    \[
    \Mq_k - \Ms_k \geq \kmlv \Delta^2_k,
    \]
    where
    \[
    \kmlv := \frac{\kncr\kbV  \ap \varsigma_0 }{4(1+ \sqrt{\pI})\Delta_\mathrm{max}}\min \left \{ \an, \frac{\an \ab}{\Delta_\mathrm{max}}, \frac{1}{8\Delta_\mathrm{max}}\right \}.
    \]
\end{lemma}
\begin{proof}
    Full proof provided in Appendix~\appB. Main idea: when $\|\bV_k\|$ is large, Assumption~\ref{as: ineq norm cauchy} gives normal reduction proportional to $\Delta_k$, and  \eqref{eq: byrd simga update} then gives a bound on the model reduction. 
\end{proof}
Before proving the next Lemma, we require the following assumption that $\{\bV_k\}$ remains bounded away from zero.

\begin{assumption}\label{as: ineq bounded R}
    The sequence of slack variables $\{\bV_k\}_{k=0,1,\dots}$ remains bounded away from zero. This implies there exists a constant $\kDmin > 0$ such that $\svmin(\sfU_k) \geq \kDmin$ for all $k$. We also assume  there exists a constant $\kABmin >0$ such that $\kABmin  \leq \svmin(\sfAB_k)$ for all $k$.
\end{assumption}
%\nfcomment{should we explicitly say that $\nu_ \mathrm{min}$ represents the smallest singular value? I've just never seen anything other than $\sigma_\mathrm{min}$ used before. }\sscomment{It is defined in the Notation paragraph at the end of Section~1.}
\vspace{-1em}\begin{remark}\label{rem: slack}
The two parts of Assumption~\ref{as: ineq bounded R} play different roles.
Since $\|\sfA_k^\top\bm{y}\|=\|(\sfAB_k)^\top(\bm{y};\bm{0})\|\ge\kABmin\|\bm{y}\|$ for every $\bm{y}\in\mbR^{\pE}$, the bound $\svmin(\sfAB_k)\ge\kABmin$ implies $\svmin(\sfA_k)\ge\kABmin$, that is, the LICQ for the equality constraints, uniformly in $k$. 
The bound $[\bV_k]_i\ge\kDmin$ limits the scope of the convergence result. Theorem~\ref{th: main} shows that $\bh_k+\bV_k\to\bm{0}$ along a subsequence of the iterates. With slacks bounded away from zero, every limit point $\bx^*$ of that subsequence therefore satisfies $h_i(\bx^*)\le-\kDmin<0$ for all $i$, and the multiplier estimates $\multI_k=\theta_k\sfU_k^{-1}\bone$ satisfy $\|\multI_k\|\le\sqrt{\pI}\,\theta_k/\kDmin\to0$. In other words, under Assumption~\ref{as: ineq bounded R} the inequality constraints are inactive at these limit points, and Theorem~\ref{th: main} certifies first-order stationarity at solutions that lie in the interior of the inequality constraints. The same restriction is present in \cite{fang2026}. We leave the handling of active inequality constraints to future work. % previously ``covering the active...''
\end{remark}

We also introduce the null space decomposition of the normal step, 
\begin{equation}\label{eq: ineq normal decomp}
    \bsn_k = (\sfAB_k)^\top \bsnR_k + \sfABN_k \bsnN_k.
\end{equation}
Since the columns of $\sfABN_k$ form an orthonormal basis for $\text{Null}(\sfAB_k)$, we have that $(\sfAB_k)^\top \bsnR_k \in \text{Range}((\sfAB_k)^\top)$ and $\sfABN_k \bsnN_k \in \text{Null}(\sfAB_k)$. To ensure that the main purpose of the normal step is to improve feasibility, we impose the following assumption:

\begin{assumption}\label{as: ineq null decomp}
     There exists $\knsd >0$ such that the normal step satisfies
     \[
     \| \bsnN_k\| \leq\knsd\| \bsnR_k\| 
     \]
    and $\bsnR_k = 0$ whenever $(\sfAB_k)^\top\bcB_k = \bm{0}$, implying $\bsn_k = 0$ whenever $(\sfAB_k)^\top\bcB_k =\bm{0}$. %\sscomment{we had a typo in equality paper; should have had $A^R_k c_k$ instead of $A^N_k c_k$}
     % and $\bsnR_k = 0$ whenever \ssedit{$\bcB_k = \bm{0}$}, implying $\bsn_k = 0$ whenever \ssedit{$\bcB_k =\bm{0}$}.\sscomment{The condition was written as $\mathsf{R}^{\mathrm{N}}_k\bm{r}_k=0$, which is not defined: the matrix has $d-\pE$ columns and the vector has $\pE+\pI$ entries. What the proof of Lemma~\ref{lem: bound sn small V} uses is that the normal step vanishes when the constraint vector does. The corresponding assumption in \cite{Felice2026} has the analogous expression $\mathsf{A}^{\mathrm{N}}_k\bm{c}_k=0$.}
\end{assumption}

% \lrcomment{with small modification for $\ab$} 
The next lemma is the counterpart of \cite[Lemma~5.1]{Felice2026} for slacks of moderate size. Cases~1 and~2 of its proof follow \cite[Lemma~15.4.21]{Conn2000}; Case~3 is new and accounts for the fraction-to-the-boundary parameter $\ab$.

\begin{lemma}[{cf.\ \cite[Lemma~5.1]{Felice2026}}]\label{lem: bound sn small V}
   Suppose Assumptions~\ref{as: ineq norm cauchy}, \ref{as: ineq bounded R}, and \ref{as: ineq null decomp} hold and
   $
   \|\bV_k\|_\infty \leq \kbV
   $ 
   for $\kbV$ as defined in Lemma~\ref{lem: bound mn large V}. Then for all such $k$, there is a constant $\kbonhat>0$ such that,
    \[
    \kbonhat \| \bsn_k \| \leq\mnq_k - \mnn_k \leq \| \bcB_k\|,
    \]
    where 
    \[
    \kbonhat:= \frac{\kncr \kABmin}{2}\min \left \{1, \frac{\kABmin^3}{2\kABmaxhat^2(\kABmaxhat+ \knsd)}, \frac{\ab}{\Delta_\mathrm{max}} \right \}, 
    \]
    and $\kABmaxhat :=\sqrt{\kuA^2+ \kuJ^2} + \kbV $.
\end{lemma}
The proof is given in Appendix~\appB.

The next two Lemmas complement Lemma~\ref{lem: bound mn large V} to show that the merit reduction is bounded for small slack values as well. Before showing the next Lemma, note the following decomposition of the interpolation model $Q_k$ after taking the normal step $\bsn_k = (\bsnx_k, \bsnv_k) $:
\begin{equation}\label{eq: Qn decomp}
    \Qq_k - \Qn_k := Q_k(\bX_k) - Q_k(\bX_k + \bsnx_k) = -\bG_k^\top \bsnx_k - \frac{1}{2}(\bsnx_k)^\top \sfH_k \bsnx_k.
\end{equation}
We also decompose the reduction in the barrier contribution as
\begin{equation}\label{eq: Bk decomp}
    \mbaq_k - \mban_k := \mba_k(\bm{0}) - \mba_k(\bsn_k) = \theta_k \bone^\top\bsnv_k - \frac{1}{2}\theta_k \|\bsnv_k\|^2, 
\end{equation}
since $(\bsnv_k)^\top\bsnv_k = \|\bsnv_k\|^2$ and the $\sum_{i=1}^{\pI} \ln V_{k,i}$ terms cancel.

\begin{lemma}[{cf.\ \cite[Lemma~5.2]{Felice2026}}]\label{lem: bound M small V} Suppose Assumptions~\ref{as: ineq bounded H}, \ref{as: ineq norm cauchy}, \ref{as: ineq bounded R}, and \ref{as: ineq null decomp} hold. Then there exists a constant $ \kmtnhat>0$ such that for  $\kbV>0$ as defined in Lemma~\ref{lem: bound mn large V} we have
    \[
    \mathbb{P}(\{\Mq_k - \Ms_k < \Mtq_k - \Mtt_k + (\varsigma_k - \kmtnhat)(\mnq_k - \mnn_k) \}\cap  \{ \|\bV_k\|_\infty \leq \kbV \}\quad \text{i.o.}) = 0,
    \]
    where 
    \[
    \kmtnhat := \frac{\kmge\Delta_\mathrm{max} + \kug+ \theta_0 \sqrt{\pI}}{\kbonhat}+ \frac{(\kuH + \theta_0)(\kuc+\kuh + \sqrt{\pI}\kbV)}{2\kbonhat^2}.
    \]
\end{lemma}
The proof is given in Appendix~\appB.

\begin{lemma}[{cf.\ \cite[Lemma~5.4]{Felice2026}}]\label{lem: bound M by Mt small V}
    Suppose Assumptions~\ref{as: ineq bounded H},  \ref{as: ineq norm cauchy}, \ref{as: ineq tan cauchy}, \ref{as: ineq bounded R}, and \ref{as: ineq null decomp} hold. 
    Then there exists $\kmtbhat:=  \min \{ 1, \frac{\ap \varsigma_0}{\kmtnhat}\}$ such that for $\kbV>0$ as defined in Lemma~\ref{lem: bound mn large V}
    \[
    \mathbb{P}(\{\Mq_k- \Ms_k < \kmtbhat(\Mtq_k - \Mtt_k)\} \cap \{ \|\bV_k\|_\infty \leq \kbV\} \quad \text{i.o}) = 0.
    \]
\end{lemma}
The proof is given in Appendix~\appB.

The next Lemma is a bridge from Lemma~\ref{lem: bound mn large V} and Lemma~\ref{lem: bound M by Mt small V} to bounded $\{\bV_k\}$ and shows that the model merit improvement is eventually bounded below on a successful iteration almost-surely, regardless of the value of $\|\bV_k\|_\infty$. 
\begin{lemma}\label{lem: bound M successful small V}
    Suppose Assumptions~\ref{as: ineq bounded H},  \ref{as: ineq norm cauchy}, \ref{as: ortho Z}, \ref{as: ineq tan cauchy}, \ref{as: ineq bounded R}, and \ref{as: ineq null decomp} hold and let $\mcS$ be the set of all successful iterations. Then there exists $\kmav:= \min\{ \frac{\ap \varsigma_0\knmr}{\Delta_\mathrm{max}}, \kmtbhat\ktmr, \kmlv\}$ such that %for $\kbV>0$ as defined in Lemma~\ref{lem: bound mn large V}
    \[
    \mathbb{P}(\{\Mq_k- \Ms_k < \kmav\Delta_k^2\} \cap \{ k \in \mcS\} \quad \text{i.o}) = 0,
    \]
    for 
    \[
    \knmr:= \frac{\kncr\kABmin}{2}\min \left \{ \an, \frac{\an \ab}{\Delta_\mathrm{max}}, \frac{\kABmin \krcthat}{\kABmaxhat^2} \right \}
    \]
    and 
    \[
      \ktmr := \frac{\ktcr \mu}{4} \min \left \{ \atg, \frac{\atg\ab}{\Delta_\mathrm{max}} , \frac{\mu}{2\kuHB} \right \},\quad \krcthat := \frac{\mu}{2(1+\kuHB/\kbonhat)}.
    \]
\end{lemma}
\begin{proof}
    Let $\Omega_0$ be the null set of Lemma~\ref{lem: bound M by Mt small V}. Fix $\omega\notin\Omega_0$ and drop it for ease of exposition; let $K$ be large enough that $\Mq_k- \Ms_k \ge \kmtbhat(\Mtq_k - \Mtt_k)$ for all $k\ge K$ with $\|\bV_k\|_\infty \leq \kbV$. Take $k\ge K$ with $k \in \mcS$. If $\|\bV_k\|_\infty > \kbV$, the claim is Lemma~\ref{lem: bound mn large V}; so suppose that $\|\bV_k\|_\infty \leq \kbV$. Distinguish the cases $\|\bcB_k\| \geq \krcthat \Delta_{k}$ and $\|\bcB_k\| < \krcthat \Delta_{k}$, and use Assumptions~\ref{as: ineq norm cauchy} and~\ref{as: ineq tan cauchy} together with the fact that $k$ is successful. The full proof is given in Appendix~\appB.
   \end{proof}

Next we define an auxiliary scaled merit function
\[
\Psi_k (\varsigma, \theta) = \frac{\Phiq_k(\varsigma ,\theta) - \fmin}{\varsigma} = \frac{\bar F_k - \fmin- \theta \sum_{i=1}^{\pI}\ln V_{k,i}}{\varsigma} + \|\bcB_k\|.
\] 

A fact that will prove useful is that $\Psi_k$ is bounded below almost-surely. 
\begin{lemma}\label{lem: bounded below Psi by V}
    There exists  constants $\kPsione, \kPsitwo >0$ such that 
    \[
    \mbP \left ( \Psi_k(\varsigma_k, \theta_k) < \|\bV_k\| - \kPsione - \kPsitwo \ln V_{\max,k}\quad \text{i.o }\right) = 0,
    \]
    where 
    $
    \kPsione := \frac{\kmfe}{\varsigma_0} + \kuh,
    \quad \kPsitwo :=\frac{\theta_0\pI}{\varsigma_0}, \quad \text{and}\quad V_{\max,k} : = \max \{ 1, \|\bV_k\|\}.$
\end{lemma}
\begin{proof}
     Let $\Omega_0$ be the null set of Theorem~\ref{th: ineq function est accuracy} with $\alpha=0$. Fix $\omega\notin\Omega_0$ and drop it for ease of exposition; let $K$ be large enough that $|\Fbar_k-f_k|\le \kmfe$ for all $k\ge K$. For such $k$ we have $\frac{ \bar F_k - \fmin}{\varsigma_k}\geq-\frac{\kmfe}{\varsigma_0}$ and $  \| \bcB_k\| \geq  \| \bV_k\| - \kuh$. Noting the following
     \[
      -  \frac{\theta_k}{\varsigma_k}\sum_{i=1}^{\pI} \ln V_{k,i}  \geq -\frac{\theta_0\pI}{\varsigma_0}\ln V_{\max,k},
     \]
    completes the result.

\qed
\end{proof}

 % Let $\{k_l\}$ denote the sequence of successful iterations and define
 % \[
 % L_k := \sum_{i=1}^{\pI} \ln V_{k,i}
 % \]
 % and
 % \[
 % \bar D_{k_l} := \bar F_{k_{l + 1}} - \Fbar_{k_l}^{\mathrm{s}}
 % \]

\begin{lemma}\label{lem: bound successful Psi and error}
     Suppose Assumptions~\ref{as: ineq bounded H},  \ref{as: ineq norm cauchy}, \ref{as: ortho Z}, \ref{as: ineq tan cauchy}, \ref{as: ineq bounded R}, and \ref{as: ineq null decomp} hold and let $\{k_l\}$ denote the sequence of successful iterations and define
 \[
 L_k := \sum_{i=1}^{\pI} \ln V_{k,i}
 \quad 
 \text{and} \quad 
 \bar D_{k_l} := \bar F_{k_{l + 1}} - \Fbar_{k_l}^{\mathrm{s}}.
 \]%\sscomment{use $\bar D$ instead of $\epsilon$ here to stay consistent with other ASTRO-DF papers} 
 Then for any pair of consecutive successful iterations $k_l$ and $k_{l+1}$
    \begin{align*}
    \Psi_{k_{l+1}} (\varsigma_{k_{l+1}}, \theta_{k_{l+1}}) \leq &\Psi_{k_l}(\varsigma_{k_l}, \theta_{k_l})+ \frac{ \bar D_{k_l}- \eta_1( \Mq_{k_l} - \Ms_{k_l})}{\varsigma_{k_l}} \\&+\left (\frac{1}{\varsigma_{k_{l+1}}} - \frac{1}{\varsigma_{k_l}}\right )\left ( \bar F_{k_{l+1}} - \fmin - \theta_{k_l}L_{k_{l+1}}\right) + \frac{\theta_{k_l} - \theta_{k_{l+1}} }{\varsigma_{k_{l+1}}}L_{k_{l+1}}.    \end{align*}
    Furthermore, for any exponent $\alpha \in \{0,1,2\}$ and any constant $\kappa >0$,
    \[
    \mbP\left( |\bar D_{k_l}| > \kappa(1+ \trinc^\alpha) \Delta^\alpha_{k_l} \quad \text{i.o }\right)  =0. 
    \] %\sscomment{can this part be a separate result or does it need to be as part of this lemma?} \nfcomment{can be separated, this plus Lemma \ref{lem: V bounded} was originally all one big lemma but these results are useful for $\Delta_k \to 0$}
\end{lemma}
\begin{proof}
    The first claim holds on every sample path and uses no accuracy result. Let $\{k_l\}$ be the sequence of all successful iterations. Use the acceptance criteria (Alg~\ref{alg: sqp} Line \ref{alg line: crit} and the fact that $(\bX_k, \bV_k)$ does not change on unsuccessful iterations to bound $\Psi_{k_{\ell+1}}-\Psi_{k_\ell}$. To show the second claim, let $\Omega_0$ be the null set of Theorem~\ref{th: ineq function est accuracy} for the given $\alpha$ and with $\kappa$ in place of $\kmfe$. Fix $\omega\notin\Omega_0$ and drop it for ease of exposition; let $K$ be large enough that $|\Fbar_k^i-f_k^i| \leq \kappa\Delta_k^\alpha$ for all $k\ge K$ and all $i\in\{0,1,\dots,2d,\mathrm{s}\}$, and take $k_l\ge K$. Noting $\Delta_{k_{l+1}} \leq \trinc\Delta_{k_l}$ completes the result. Full proof in Appendix~\appB.
\end{proof}
% \nfcomment{New lemma}
\begin{lemma}\label{lem: V bounded}
     Suppose Assumptions~\ref{as: ineq bounded H},  \ref{as: ineq norm cauchy}, \ref{as: ortho Z}, \ref{as: ineq tan cauchy}, \ref{as: ineq bounded R}, and \ref{as: ineq null decomp} hold. Then the sequence $\{ \bV_k\}_{k=0}^\infty$ is bounded with probability 1. That is 
    \[
    \mbP \left ( \sup_{k\geq 0} \| \bV_k\| < \infty\right )=1.
    \]
    This implies there exists an almost surely finite random variable $\CuV>0$ such that   %constant $\CuV>0$ such that 
    $\|\bV_k\| \leq \CuV$ for all $k$, almost-surely. 
\end{lemma}

\begin{proof}
    Let $\Omega_0$ be the union of the null sets of Lemma~\ref{lem: bound M successful small V}, of Lemma~\ref{lem: bounded below Psi by V}, of Theorem~\ref{th: ineq function est accuracy} with $\alpha=0$, and of the second claim of Lemma~\ref{lem: bound successful Psi and error} with $\alpha=2$ and $\kappa=\eta_1\kmav/(2(1+\trinc^2))$. For sufficiently large $k \in \mcS$ the estimation error $\bar D_k$ is absorbed by the model decrease, and can thus be dropped from the upper bound. Then use a telescoping sum argument and logarithmic growth bound to show $\|\bV_k\|$ bounded above almost surely. Full proof in Appendix~\appB.     
\end{proof}
A useful consequence of Lemma \ref{lem: V bounded} is that $\|\sfAB_k\|$ is bounded above almost-surely.

\begin{corollary}\label{cor: bounded R}
     Suppose Assumptions~\ref{as: ineq bounded H},  \ref{as: ineq norm cauchy}, \ref{as: ortho Z}, \ref{as: ineq tan cauchy}, \ref{as: ineq bounded R}, and \ref{as: ineq null decomp} hold. Then there exists an almost-surely finite random variable $\CABmax:= \sqrt{\kuA^2 + \kuJ^2}+ \CuV$ such that $\svmax(\sfAB_k) \leq \CABmax$ with probability 1.
\end{corollary}
\begin{proof}
Since $\| \sfAB_k\| \leq \sqrt{\kuA^2 + \kuJ^2}  + \|\bV_k\|_\infty,$ noting by Lemma~\ref{lem: V bounded} $\|\bV_k\|_\infty \leq \|\bV_k\|_2 \leq \CuV$ completes the proof. 
\qed
\end{proof}

This Corollary of Lemma~\ref{lem: V bounded} will be useful when showing $\lim_{k\to \infty} \Delta_k =0$. 
\begin{corollary}\label{cor: lb Psi}
     Suppose Assumptions~\ref{as: ineq bounded H},  \ref{as: ineq norm cauchy}, \ref{as: ortho Z}, \ref{as: ineq tan cauchy}, \ref{as: ineq bounded R}, and \ref{as: ineq null decomp} hold. Then there exists an almost-surely finite random variable $\kPsi >0$ such that 
    \[
    \mbP \left ( \Psi_k(\varsigma_k, \theta_k )< - \kPsi \quad \text{i.o }\right) = 0,
    \]
    where 
    $
    \kPsi := \kPsione+ \kPsitwo \ln \max \{1, \CuV\}.
    $
\end{corollary}
\begin{proof}
     Let $\Omega_0$ be the union of the null sets of Lemma~\ref{lem: bounded below Psi by V} and Lemma~\ref{lem: V bounded}. Fix $\omega\notin\Omega_0$ and drop it for ease of exposition; let $K$ be large enough that the inequality of Lemma~\ref{lem: bounded below Psi by V} holds for all $k\ge K$, that is,  $\Psi_k(\varsigma_k, \theta_k) \geq \|\bV_k\| - \kPsione - \kPsitwo \ln V_{\max,k}$.
    Since $V_{\max,k} = \max \{ 1, \|\bV_k\|\} \leq \max \{1, \CuV\}$ we have $ \ln V_{\max,k} \leq \ln \max \{1, \CuV\}$ and $\Psi_k(\varsigma_k, \theta_k) \geq - \kPsione - \kPsitwo \ln \max \{1, \CuV\}$.  
\qed
\end{proof}

\begin{corollary}[{cf.\ \cite[Lemma~5.1]{Felice2026}}]\label{cor: wsc lemma 2}
        Suppose Assumptions~\ref{as: ineq bounded H},  \ref{as: ineq norm cauchy}, \ref{as: ortho Z}, \ref{as: ineq tan cauchy}, \ref{as: ineq bounded R}, and \ref{as: ineq null decomp} hold. Then there is an almost surely finite random variable $\kbon>0$ such that, with probability one, for all $k$, %\nfcomment{This result holds for all $k$ (don't need $k$ to be sufficiently large) but our upper bound on $\bV_k$ is almost sure, so I think this is almost sure too.}\sscomment{Agreed: it holds for all $k$ on the event $\{\sup_k\|\bV_k\|<\infty\}$, which has probability one by Lemma~\ref{lem: V bounded}. The same applies to Corollary~\ref{cor: wsc lemma 5}.}
    \[
    \kbon \| \bsn_k \| \leq\mnq_k - \mnn_k \leq \| \bcB_k\|,
    \]
    where
    \[
    \kbon := \frac{\kncr \kABmin}{2}\min \left \{1, \frac{\kABmin^3}{2\CABmax^2(\CABmax+ \knsd)}, \frac{\ab}{\Delta_\mathrm{max}} \right \}. 
    \]
\end{corollary}

\begin{proof}
      Proof follows by replacing $\kABmaxhat$ with $\CABmax$ in Lemma~\ref{lem: bound sn small V}. 
      
    %   Then for all $k$  we have 
    %  \begin{equation}
    %  \kbon \|\bsn_k\| \leq \mnq_k - \mnn_k \leq \|\bcB_k\|.
    % \end{equation}
\qed
\end{proof}

Another useful result of Lemma~\ref{lem: V bounded} is that the  bound on the merit improvement from Lemma~\ref{lem: bound M by Mt small V} holds regardless of the value of $\|\bV_k\|_\infty$.

\begin{corollary}[{cf.\ \cite[Lemmas~5.2 and~5.4]{Felice2026}}]\label{cor: WSC lemma 3} 
     Suppose Assumptions~\ref{as: ineq bounded H},  \ref{as: ineq norm cauchy}, \ref{as: ortho Z}, \ref{as: ineq tan cauchy}, \ref{as: ineq bounded R}, and \ref{as: ineq null decomp} hold . 
    Then there exist two almost-surely finite random variables $\kmtn >0$ and $\kmtb:=  \min \{ 1, \frac{\ap \varsigma_0}{\kmtn}\}$ such that 
    \[
    \mathbb{P}(\Mq_k - \Ms_k < \Mtq_k - \Mtt_k + (\varsigma_k - \kmtn)(\mnq_k - \mnn_k) \quad \text{i.o }) = 0
    \]
    and
    \[
    \mathbb{P}(\Mq_k- \Ms_k < \kmtb(\Mtq_k - \Mtt_k)\quad \text{i.o}) = 0,
    \]
    where 
    \[
    \kmtn := \frac{\kmge\Delta_\mathrm{max} + \kug+ \theta_0 \sqrt{\pI}}{\kbon}+ \frac{(\kuH + \theta_0)(\kuc+\kuh + \CuV)}{2\kbon^2}.
    \]
\end{corollary}
\begin{proof}
    Let $\Omega_0$ be the union of the null sets of Theorem~\ref{th: ineq grad est accuracy} and Lemma~\ref{lem: V bounded}. Fix $\omega\notin\Omega_0$ and drop it for ease of exposition; let $K$ be large enough that $\|\bG_k - \nabla f_k\|\le \kmge\Delta_k$ for all $k\ge K$. By Assumption~\ref{as: ineq bounded functions} and Lemma~\ref{lem: V bounded}, $\|\bcB_k\| \leq \kuc + \kuh + \CuV$ for all $k$, and by Corollary~\ref{cor: wsc lemma 2}, $\|\bsn_k\|\le\|\bcB_k\|/\kbon$. 
    % Define
    % \[
    % \kmtn : = \frac{\kmge\Delta_\mathrm{max} + \kug+ \theta_0 \sqrt{\pI}}{\kbon}+ \frac{(\kuH + \theta_0)(\kuc+\kuh + \CuV)}{2\kbon^2}.
    % \]
   By similar argument to Lemma~\ref{lem: bound M small V}, for all $k\ge K$,
    \begin{equation}
        \Mq_k - \Ms_k \geq \Mtq_k - \Mtt_k + (\varsigma_k - \kmtn)(\mnq_k - \mnn_k).
    \end{equation}
    Carrying this bound into Lemma~\ref{lem: bound M by Mt small V} completes the proof. 
\qed
\end{proof}

\begin{corollary}[{cf.\ \cite[Lemma~5.5]{Felice2026}}]\label{cor: wsc lemma 5} Suppose Assumptions~\ref{as: ineq bounded H},  \ref{as: ineq norm cauchy}, \ref{as: ortho Z}, \ref{as: ineq tan cauchy}, \ref{as: ineq bounded R}, and \ref{as: ineq null decomp} hold. Then almost surely for all $k$ %\nfcomment{$k$ does not need to be large, but $\CABmax$ is almost-sure finite}
    \[
   \Mq_k - \Ms_k \geq \frac{1}{2}\ap \varsigma_k \kncr \kABmin \min \left( \an\Delta_k, \an \ab,\frac{\kABmin\|\bcB_k\|}{\CABmax^2}\right)
    \]
\end{corollary}
\begin{proof}
    Combining Corollary~\ref{cor: bounded R} and Assumption \ref{as: ineq norm cauchy} gives 
     \[
   \mnq_k - \mnn_k \geq \frac{1}{2}\kncr\kABmin\min \left \{ \an \Delta_k, \an \ab, \frac{\kABmin\| \bcB_k \|}{\CABmax^2}\right \}.
    \]
    Substituting this into \eqref{eq: byrd simga update} along with $\varsigma_k \geq \sigmac_k$ (Alg.~\ref{alg: sqp} Line \ref{alg line: update nu}) completes the proof. 
\qed
\end{proof}

\subsection{Vanishing Trust-Region}
Our next goal is to show $\lim_{k\to \infty} \Delta_k = 0$, a common mechanism used in derivative free trust-region convergence theory. First we show that the penalty parameter eventually reaches a maximum value that it retains for all future iterations almost-surely.

\begin{lemma}[{cf.\ \cite[Corollary~5.3]{Felice2026}}]\label{cor: wsc cor 1}
    Suppose Assumptions~\ref{as: ineq bounded H},  \ref{as: ineq norm cauchy}, \ref{as: ortho Z}, \ref{as: ineq tan cauchy}, \ref{as: ineq bounded R}, and \ref{as: ineq null decomp} hold. Then there exists an almost surely finite random variable $\sigmax>0$  such that 
    \[
    \mathbb{P}( \varsigma_k \neq \sigmax\quad \text{i.o. }) = 0.
    \]
\end{lemma}
\begin{proof}
    % Given Lemma \ref{lem: WSC lemma 3} holds and we use the same $\varsigma_k$ updating scheme, this should hold. 
    % From Assumption \ref{as: ineq norm cauchy} we have 
    % \[
    % \mnq_k - \mnn_k \geq \frac{\kncr\| (\sfAB_k)^\top \bcB_k \| }{2\|\bcB_k\|}\min \left \{ \an \Delta_k, \an \ab, \frac{\| (\sfAB_k)^\top \bcB_k \|}{\| \sfAB_k \|^2}\right \} \geq 0,
    % \]
    % which combined with \eqref{eq: byrd simga update} implies $\Mq_k-\Ms_k \geq 0$. 
    Let $\Omega_0$ be the null set of Corollary~\ref{cor: WSC lemma 3}. Fix $\omega\notin\Omega_0$ and drop it for ease of exposition; let $K$ be large enough that the first inequality of Corollary~\ref{cor: WSC lemma 3} holds for all $k\ge K$. Use Assumption~\ref{as: ineq tan cauchy} and Alg.~\ref{alg: sqp} Line \ref{alg line: update nu} to show $\varsigma_k$ can only increase finitely many times, implying the result. Full proof in Appendix~\appB. 
\end{proof}

\begin{lemma}[{cf.\ \cite[Lemma~5.7]{Felice2026}}]\label{lem: wsc lemma 7}
 Suppose Assumptions~\ref{as: ineq bounded H},  \ref{as: ineq norm cauchy}, \ref{as: ortho Z}, \ref{as: ineq tan cauchy}, \ref{as: ineq bounded R}, and \ref{as: ineq null decomp} hold. Then,
    \[
    \mathbb{P}( \Delta_k \to 0 ) = 1.
    \]
\end{lemma}
\begin{proof}
    The result holds if there are finitely many successful iterations. Otherwise let $\Omega_0$ be the union of the null sets of Lemma~\ref{lem: V bounded}, Lemma~\ref{cor: wsc cor 1}, Lemma~\ref{lem: bound M successful small V}, Corollary~\ref{cor: lb Psi}, and of the second claim of Lemma~\ref{lem: bound successful Psi and error} with $\alpha=2$ and $\kappa=\eta_1\kmav/(2(1+\trinc^2))$, as in the proof of Lemma~\ref{lem: V bounded}. Fix $\omega\notin\Omega_0$ and drop it for ease of exposition; let $K=k_{l_0}$ be a successful iteration large enough that, for all $k\ge K$, the bounds of these results hold and $\varsigma_k=\sigmax$. Again show that the stochastic error $\bar D_k$ can be absorbed by the model reduction on successful iterations. Then 
    \[
-\kPsi\le\Psi_{k_l} (\varsigma_{k_l} ,\theta_{k_l}) \leq \Psi_{K}(\varsigma_{K} ,\theta_{K}) -  \frac{\eta_1\kmav}{2\sigmax} \sum_{j = l_0}^{l-1} \Delta_{k_j}^2 + \frac{C_L\theta_0} {\sigmax},
\] where $C_L:=\pI\ln\max\{1,\CuV\}$, 
implying the result. Full proof in Appendix~\appB. 
\end{proof}

\begin{lemma}[{cf.\ \cite[Lemma~5.8]{Felice2026}}]\label{lem: wsc lemma 8}
Suppose Assumptions~\ref{as: ineq bounded H}, \ref{as: ineq norm cauchy}, \ref{as: ortho Z}, \ref{as: ineq tan cauchy}, \ref{as: ineq bounded R}, and \ref{as: ineq null decomp} and let $\mcS^\mathrm{v}$ be the set of very successful iterations (i.e. $\rho_k \geq \eta_2$ and $\pi_k \geq\mu\Delta_k$). Then there exists an almost surely finite random variable $C_\Delta$ such that
\[
    \mathbb{P}((\Delta_k < C_\Delta \pi_k) \cap (k \notin \mathcal{S}^\mathrm{v}) \quad \text{i.o.}) = 0
\]
with 
\[
C_\Delta : = \min \left \{ \frac{1}{\mu}, \frac{\kABmin \Crcs }{\CABmax^2 \hatan}, \frac{1}{2 \hatat \kuHB}, \frac{(1-\eta_2)\krhoone}{C_\phi C_\pi},  \frac{(1-\eta_2)\kmtb \krhotwo}{C_\phi}\right \}
\]
where $C_\phi : = \ke (1+ \sigmax)$ ($\ke$ from Lemma~\ref{lem: wsc lemma 1}),  $\hatan :=  \min \left (\an,\frac{\an \ab}{\Delta_\mathrm{max}} \right ), \hatat :=  \min \left (\atg,\frac{\atg \ab}{\Delta_\mathrm{max}} \right ), C_\pi : = \kmge\Delta_\mathrm{max} + \sqrt{\pI}\theta_0+ \kug + \kuc + \kuh + \CuV, \krhoone :=  \frac{1}{2}\ap \varsigma_0 \kncr \kABmin \hatan,
\krhotwo: = \frac{\ktcr \hatat}{4}$, and $\Crcs := \frac{1}{2 \left ( 1+ \frac{\kuHB}{\kbon}\right )},$ which is random.
\end{lemma}

The proof follows that of \cite[Lemma~5.8]{Felice2026} and is given in Appendix~\appB.

\begin{corollary}\label{cor: liminf pi}
Under the assumptions of Lemma~\ref{lem: wsc lemma 8}, with probability one there are infinitely many iterations $k$ at which $\Delta_k\ge C_\Delta\pi_k$. Consequently,
\[
\mbP\Big(\liminf_{k\to\infty}\pi_k=0\Big)=1 .
\]
\end{corollary}
\begin{proof}
Consider a sample path on which Lemmas~\ref{lem: wsc lemma 7} and~\ref{lem: wsc lemma 8} hold, and suppose that there is an index $K$ such that $\Delta_k<C_\Delta\pi_k$ for all $k\ge K$. By Lemma~\ref{lem: wsc lemma 8}, after possibly increasing $K$, every iteration $k\ge K$ is very successful, so $\Delta_{k+1}=\min\{\trinc\Delta_k,\Delta_\mathrm{max}\}\ge\Delta_k$ for all $k\ge K$. This contradicts $\Delta_k\to0$. Hence there is a subsequence $\{k_j\}$, which depends on the sample path, such that $\Delta_{k_j}\ge C_\Delta\pi_{k_j}$ for all $j$, and then $\pi_{k_j}\le\Delta_{k_j}/C_\Delta\to0$.
\qed
\end{proof}

We now have all the ingredients to show the convergence of C-ASTRO-DF to first-order optimality, along a subsequence of the iterates.  

\subsection{Convergence Theorem}
\begin{theorem}[{cf.\ \cite[Theorem~5.9]{Felice2026}}]\label{th: main}
    Suppose Assumptions~\ref{as: ineq bounded H}, \ref{as: ineq norm cauchy}, \ref{as: ortho Z}, \ref{as: ineq tan cauchy}, \ref{as: ineq bounded R}, and \ref{as: ineq null decomp} hold.  Then, with probability one, there exists a subsequence of iterations $\{k_j\}$ such that 
    \begin{equation}\label{eq: main liminf}
        \lim_{j\to\infty} \left \| \begin{pmatrix}
            \nabla_x \mcL (\bX_{k_j}, \multE_{k_j}, \multI_{k_j})\\
            - \theta_{k_j} \sfU_{k_j}^{-1}\bone + \multI_{k_j}\\
            \bc_{k_j}\\
            \bh_{k_j} + \bV_{k_j}
        \end{pmatrix}\right\| = 0 .
    \end{equation}
    %\lrcomment{changed $\to 0$ above to explicitly include $j\to\infty$, to try and make it clearer that this is a `liminf' type result}
    Equivalently, the limit inferior of this norm over all iterations $k$ is zero with probability one. Along such a subsequence the first-order conditions \eqref{eq: ineq KKT} of the barrier problem \eqref{eq: barrier prob} hold in the limit while $\theta_k\to0$. Moreover, every limit point of $\{\bX_{k_j}\}$ is a first-order stationary point of \eqref{eq:stoch ineq opt prob}, that is, it satisfies \eqref{eq: true KKT}; see Remark~\ref{rem: slack} for the scope of this statement.
\end{theorem}
\begin{proof}
Let $\Omega_0$ be the union of the null sets of Theorem~\ref{th: ineq grad est accuracy}, Lemma~\ref{lem: wsc lemma 7} and Corollary~\ref{cor: liminf pi}. Fix $\omega\notin\Omega_0$ and drop it for ease of exposition; let $K$ be large enough that $\|\bG_k-\nabla f_k\|\le\kmge\Delta_k$ for all $k\ge K$, and let $\{k_j\}$ be a subsequence with $\Delta_{k_j}\ge C_\Delta\pi_{k_j}$ for all $j$, which exists by Corollary~\ref{cor: liminf pi}. Since $\Delta_k\to0$ (Lemma~\ref{lem: wsc lemma 7}), $\pi_{k_j}\le\Delta_{k_j}/C_\Delta\to0$.

The third and fourth blocks of \eqref{eq: main liminf} are the components of $\bcB_k$, and $\|\bcB_{k_j}\|\le\pi_{k_j}\to0$, so $\|\bc_{k_j}\| \to 0$ and $\|\bh_{k_j} + \bV_{k_j}\| \to 0$. The second block is zero for every $k$ by the definition \eqref{eq: lag mult} of $\multI_k$.

For the first block, let $\sfAN_k\in\mbR^{d\times(d-\pE)}$ be a matrix whose columns form an orthonormal basis of the null space of $\sfA_k$, as in \cite{Felice2026}, so that $\sfAN_k(\sfAN_k)^\top=\sfI - \sfA_k^\top[\sfA_k \sfA_k^\top]^{-1}\sfA_k$. By \eqref{eq: lag mult},
\begin{align*}
\nabla_x \mcL (\bX_{k}, \multE_{k}, \multI_{k}) &=\nabla f_{k} + \sfA_{k}^\top\multE_{k} + \sfJ_{k}^\top \multI_{k}=\sfAN_k(\sfAN_k)^\top(\nabla f_{k} + \sfJ_{k}^\top \multI_{k}),\\
\bG_{k} + \sfA_{k}^\top\MultE_{k} + \sfJ_{k}^\top \multI_{k}&=\sfAN_k(\sfAN_k)^\top(\bG_{k} + \sfJ_{k}^\top \multI_{k}).
\end{align*}
Since $\sfAN_k$ has orthonormal columns, the first identity gives
\[
\|\nabla_x \mcL (\bX_{k}, \multE_{k}, \multI_{k})\|=\|(\sfAN_k)^\top(\nabla f_{k} + \sfJ_{k}^\top \multI_{k})\|,
\]
which is the counterpart of the reduced gradient $\|(\sfAN_k)^\top\nabla f_k\|$ of \cite[Theorem~5.9]{Felice2026}, and the second one gives $\|\bG_{k} + \sfA_{k}^\top\MultE_{k} + \sfJ_{k}^\top \multI_{k}\|=\|(\sfAN_k)^\top(\bG_{k} + \sfJ_{k}^\top \multI_{k})\|$. Define the matrix $\mathsf{T}_k:=\big[\,(\sfAN_k)^\top\ \ \ -(\sfAN_k)^\top\sfJ_k^\top\sfU_k^{-1}\,\big]$. Since $\multI_k=\theta_k\sfU_k^{-1}\bone$ and $\bGB_k=(\bG_k;-\theta_k\bone)$, we have $(\sfAN_k)^\top(\bG_{k} + \sfJ_{k}^\top \multI_{k})=\mathsf{T}_k\bGB_k$. Since $\sfA_k\sfAN_k=\bm{0}$, 
\[
\mathsf{T}_k(\sfAB_k)^\top=\big[\,(\sfAN_k)^\top\sfA_k^\top\ \ \ (\sfAN_k)^\top\sfJ_k^\top-(\sfAN_k)^\top\sfJ_k^\top\sfU_k^{-1}\sfU_k\,\big]=\bm{0},
\]
so $\mathsf{T}_k$ vanishes on the range of $(\sfAB_k)^\top$, whose orthogonal complement is the null space of $\sfAB_k$. Hence $\mathsf{T}_k=\mathsf{T}_k\sfABN_k(\sfABN_k)^\top$. (Equivalently, the columns of $\mathsf{T}_k^\top=(\sfAN_k;\,-\sfU_k^{-1}\sfJ_k\sfAN_k)$ form a basis of the null space of $\sfAB_k$; this is how $\sfAN_k$ and $\sfABN_k$ are related.) Using $\|\sfAN_k\|=1$, $\|\sfJ_k\|\le\kuJ$, $\|\sfU_k^{-1}\|\le1/\kDmin$ (Assumption~\ref{as: ineq bounded R}) and $\|\sfABN_k\|=1$, we obtain
\begin{align*}
\|\bG_{k} + \sfA_{k}^\top\MultE_{k} + \sfJ_{k}^\top \multI_{k}\|&=\|\mathsf{T}_k\bGB_k\|=\|\mathsf{T}_k\sfABN_k(\sfABN_k)^\top\bGB_k\|\\
&\le\Big( 1 + \frac{\kuJ}{\kDmin}\Big)\|(\sfABN_k)^\top \bGB_k\|\le\Big( 1 + \frac{\kuJ}{\kDmin}\Big)\pi_k .
\end{align*}
For all $k\ge K$,
\begin{align*}
\|\nabla_x \mcL (\bX_{k}, \multE_{k}, \multI_{k})\|&\le\|(\sfAN_k)^\top(\bG_{k} + \sfJ_{k}^\top \multI_{k})\|+\|(\sfAN_k)^\top(\nabla f_k-\bG_k)\|\\
&\le\Big( 1 + \frac{\kuJ}{\kDmin}\Big)\pi_k+\kmge\Delta_k .
\end{align*}
Along $\{k_j\}$ the right-hand side tends to zero, which proves \eqref{eq: main liminf}.

For the last statement, note that $\multI_{k}= \theta_{k} \sfU_{k}^{-1}\bone > \bm{0}$ and $[\multI_k]_i[\bV_{k}]_i = \theta_{k}\to0$, because $\theta_k=(\ad)^k\theta_0$. By Assumption~\ref{as: ineq bounded R}, $\|\multI_k\|\le\sqrt{\pI}\,\theta_k/\kDmin\to0$, and, since $\svmin(\sfA_k)\ge\kABmin$ (Remark~\ref{rem: slack}), the multipliers $\multE_k$ are bounded: $\|\multE_k\|\le(\kug+\kuJ\|\multI_k\|)/\kABmin$. Let $\bx^*$ be a limit point of $\{\bX_{k_j}\}$. Passing to a further subsequence along which $\multE_{k}$ converges to some $\multE^*$ and using the continuity of $\nabla f$, $\bc$, $\bh$, $\sfA$ and $\sfJ$, we obtain $\nabla f(\bx^*)+\sfA(\bx^*)^\top\multE^*=\bm{0}$ and $\bc(\bx^*)=\bm{0}$, while $\bh_{k_j}+\bV_{k_j}\to\bm{0}$ with $\bV_{k_j}>\bm{0}$ gives $\bh(\bx^*)\le\bm{0}$. Hence \eqref{eq: true KKT} holds at $\bx^*$ with $\multI^*=\bm{0}$.
\qed
\end{proof}

\section{Conclusions}\label{sec:conclusion}

We proposed an interior-point trust-region method for optimization problems in which the objective can only be estimated by simulation while the equality and inequality constraints are deterministic. The method combines the slack-variable logarithmic-barrier reformulation and the Byrd--Omojokun composite steps of deterministic interior-point sequential quadratic programming with the adaptive sampling rule of ASTRO-DF, which ties the number of replications at a point to the trust-region radius and local %to the estimated 
variability.

Because the sampling rule makes every function estimate eventually accurate with probability one, the analysis proceeds along sample paths. Its main new ingredient is a lower bound on the model decrease at successful iterations that holds whatever the size of the slack variables and that absorbs the error committed when the incumbent is estimated anew. This yields boundedness of the slack variables without assuming it, and from there an eventually constant penalty parameter, a vanishing trust-region radius, and first-order criticality in the limit along a subsequence of the iterates.

%The results have two limitations. First, 
As in the closest related work, the analysis assumes that the slack variables stay away from zero, so that the limit points it covers are those at which the inequality constraints are inactive. Removing this assumption %requires reducing the barrier parameter only when the current barrier problem has been solved accurately enough, together with multiplier estimates whose sign is controlled, and 
is the subject of ongoing work. %Second, criticality is obtained along a subsequence; convergence of the whole sequence, 
Iteration and sample complexity bounds %, and a numerical study 
are left for future work, as are extensions to constraints that are themselves estimated by simulation and to sampling schemes that reuse replications across the points evaluated in an iteration.

\section*{ACKNOWLEDGMENTS}
This research was partially supported by National Science Foundation Grant CMMI-2226347, OAC-2410949, Office of Naval Research Grant N000142412398, and Australian Research Council award DE240100006.
% Reducing font size (to 9pt) for References & Author Biagraphies
\footnotesize

\section*{Appendix \appA: Cauchy Decrease of the Normal and Tangent Models}

This appendix shows that the Cauchy steps of the two subproblems satisfy Assumptions~\ref{as: ineq norm cauchy} and~\ref{as: ineq tan cauchy} with $\kncr=\ktcr=1$. The two assumptions therefore hold, with $\kncr,\ktcr\in(0,1)$, for any steps that achieve at least these fractions of the Cauchy decrease. The argument is that of \cite{Byrd2000} and rests on the following elementary fact. Let $a\in\mbR$, $b\ge0$ and $t>0$, and let $\psi(z):=\frac12az^2-bz$. Then
\begin{equation}\label{eq: 1d cauchy}
\min_{0\le z\le t}\psi(z)\le-\frac b2\min\Big\{t,\frac{b}{|a|}\Big\},
\end{equation}
where $b/|a|$ is read as $+\infty$ if $a=0$. Indeed, if $a>0$ and $b/a\le t$, the minimizer is $z=b/a$ and $\psi(b/a)=-b^2/(2a)$; if $a>0$ and $b/a>t$, then $at<b$ and $\psi(t)<\frac12bt-bt=-\frac12bt$; and if $a\le0$, then $\psi(t)\le-bt$.

\paragraph{Normal step.} Every feasible point of \eqref{eq: cauchy normal prob} is feasible for \eqref{eq: rescaled normal step}. Consider the squared residual
\[
w_k (\bs) := \frac{1}{2}\| \bcB_k +\sfAB_k \bs\|^2= \frac{1}{2} \|\bcB_k\|^2 + (\bcB_k)^\top \sfAB_k \bs + \frac{1}{2} \bs^\top (\sfAB_k)^\top \sfAB_k \bs ,
\]
which has the same minimizers as $\mn_k$ and whose gradient at $\bs=\bm{0}$ is $(\sfAB_k)^\top\bcB_k$. If $(\sfAB_k)^\top\bcB_k=\bm{0}$, which under Assumption~\ref{as: ineq bounded R} means $\bcB_k=\bm{0}$, the normal model is already zero and the inequality of Assumption~\ref{as: ineq norm cauchy} is read as $0\ge0$; so suppose that $(\sfAB_k)^\top\bcB_k\neq\bm{0}$. The Cauchy step $\bsnC_k$ minimizes $w_k$ along the steepest-descent ray $\bs(z):=-z(\sfAB_k)^\top\bcB_k$, $z\ge0$, subject to $\|\bs(z)\|\le\hatdeln_k$, that is, over $0\le z\le\hatdeln_k/\|(\sfAB_k)^\top\bcB_k\|$. Along the ray,
\[
w_k(\bs(z))-w_k(\bm{0})=\frac{z^2}{2}\|\sfAB_k(\sfAB_k)^\top\bcB_k\|^2-z\|(\sfAB_k)^\top\bcB_k\|^2 ,
\]
so \eqref{eq: 1d cauchy} with $a=\|\sfAB_k(\sfAB_k)^\top\bcB_k\|^2$, $b=\|(\sfAB_k)^\top\bcB_k\|^2$ and $t=\hatdeln_k/\|(\sfAB_k)^\top\bcB_k\|$, together with $a\le\|\sfAB_k\|^2b$, gives
\begin{equation}\label{eq: w cauchy}
w_k(\bm{0})-w_k(\bsnC_k)\ge\frac{\|(\sfAB_k)^\top\bcB_k\|}{2}\min\Big\{\hatdeln_k,\frac{\|(\sfAB_k)^\top\bcB_k\|}{\|\sfAB_k\|^2}\Big\}.
\end{equation}
To pass from $w_k$ to $\mn_k$, note that $\mn_k(\bsnC_k)=\|\bcB_k+\sfAB_k\bsnC_k\|\le\|\bcB_k\|=\mn_k(\bm{0})$, so that
\begin{align*}
2\big(w_k(\bm{0})-w_k(\bsnC_k)\big)&=\big(\mn_k(\bm{0})-\mn_k(\bsnC_k)\big)\big(\mn_k(\bm{0})+\mn_k(\bsnC_k)\big)\\
&\le2\|\bcB_k\|\big(\mn_k(\bm{0})-\mn_k(\bsnC_k)\big).
\end{align*}
With \eqref{eq: w cauchy} and $\hatdeln_k=\min\{\an\Delta_k,\an\ab\}$ this yields
\[
\mn_k(\bm{0}) - \mn_k(\bsnC_k)\ge\frac{\|(\sfAB_k)^\top\bcB_k\|}{2\|\bcB_k\|}\min\Big\{\an\Delta_k,\an\ab,\frac{\|(\sfAB_k)^\top\bcB_k\|}{\|\sfAB_k\|^2}\Big\},
\]
which is the inequality of Assumption~\ref{as: ineq norm cauchy} with $\kncr=1$.

\paragraph{Tangent step.} If $\bGBN_k=\bm{0}$ there is again nothing to prove, so suppose that $\bGBN_k\neq\bm{0}$. Every feasible point $\bstN$ of the reduced problem \eqref{eq: tangent cauchy prob} gives a feasible point $\sfABN_k\bstN$ of \eqref{eq: rescaled tangent step}. The Cauchy step is $\bStC_k:=-z^*\sfABN_k\bGBN_k$, where $z^*$ minimizes $\Mt_k(-z\sfABN_k\bGBN_k)$ over $0\le z\le\hatdelt_k/\|\bGBN_k\|$. By the definitions of $\Mt_k$, $\bGBN_k$ and $\sfHBN_k$, and since $\Mt_k(\bm{0})=0$,
\[
\Mt_k(-z\sfABN_k\bGBN_k)-\Mt_k(\bm{0})=\frac{z^2}{2}(\bGBN_k)^\top\sfHBN_k\bGBN_k-z\|\bGBN_k\|^2 ,
\]
so \eqref{eq: 1d cauchy} with $a=(\bGBN_k)^\top\sfHBN_k\bGBN_k$, $b=\|\bGBN_k\|^2$ and $t=\hatdelt_k/\|\bGBN_k\|$, together with $|a|\le\|\sfHBN_k\|\,b$ and $\hatdelt_k=\min\{\atg\Delta_k,\atg\ab\}$, gives
\[
\Mt_k(\bm{0}) - \Mt_k(\bStC_k) \geq \frac{1}{2} \| \bGBN_k\| \min \Big\{ \atg\Delta_k,\atg\ab, \frac{\| \bGBN_k\|}{ \|\sfHBN_k\|}\Big\},
\]
which is the inequality of Assumption~\ref{as: ineq tan cauchy} with $\ktcr=1$.

\section*{Appendix \appB: Deferred Proofs}

This appendix contains the proofs of Lemmas~\ref{lem: wsc lemma 1},
\ref{lem: bound mn large V},
\ref{lem: bound sn small V},
\ref{lem: bound M small V},
\ref{lem: bound M by Mt small V},
\ref{lem: bound M successful small V},
\ref{lem: bound successful Psi and error},
\ref{lem: V bounded},
\ref{cor: wsc cor 1},
\ref{lem: wsc lemma 7},
\ref{lem: wsc lemma 8}. They adapt the corresponding arguments of \cite{Felice2026} to the scaled barrier subproblem, and they use the conventions on sample paths, on the index $K$ and on constants that are stated at the beginning of Section~\ref{sec:conv}.

\begin{proof}[of Lemma~\ref{lem: wsc lemma 1}]
    Let $\Omega_0$ be the union of the null sets of Theorem~\ref{th: ineq function est accuracy} with $\alpha=2$ and of Lemma~\ref{lem: model accuracy}. Fix $\omega\notin\Omega_0$ and drop it for ease of exposition; let $K$ be large enough that, for all $k\ge K$, $|\Fbar_k^{\mathrm{s}}-f_k^{\mathrm{s}}|\le \kmfe\Delta_k^{2}$ and $|f(\bX_k+\bs)-Q_k(\bX_k+\bs)|\le\kflm\Delta_k^2$ whenever $\|\bs\|\le\Delta_k$. We show that the bound of the lemma holds for all $k\ge K$. Write $Q_k^{\mathrm{s}} := Q_k(\bXs_k)$. Since $\bXs_k=\bX_k+\bSx_k$ with $\|\bSx_k\|\le\|\btilS_k\|\le\Delta_k$,
    \[
    |\Fbar_k^{\mathrm{s}} - Q_k^{\mathrm{s}} |  \leq | \Fbar_k^{\mathrm{s}} - f_k^{\mathrm{s}}| + | f_k^{\mathrm{s}} - Q_k^{\mathrm{s}} | \leq (\kmfe + \kflm) \Delta_k^2 .
    \]
    Let $\delta\bcB_k$ be the difference in the constraint residual evaluated after sampling $\bXs_k$ and the linearized approximation of the constraint residual. That is 
    \begin{align}
        \delta\bcB_k& := \left |\left \| \begin{pmatrix}
            \bc_k^{\mathrm{s}}\\ \bh_k^{\mathrm{s}} + \bV_k + \sfU_k \btilSv_k 
        \end{pmatrix}\right \| - \left \| \begin{pmatrix}
            \bc_k^{0} + \sfA_k \btilSx_k\\ \bh_k^{0} + \bV_k+ \sfJ_k\btilSx_k + \sfU_k \btilSv_k 
        \end{pmatrix}\right \|\right|\\
        & \leq \left \| \begin{pmatrix}
            \bc_k^{\mathrm{s}} -\bc_k^{0} - \sfA_k \btilSx_k\\ \bh_k^{\mathrm{s}} - \bh_k^{0} - \sfJ_k\btilSx_k 
        \end{pmatrix}\right \|  \quad \text{(reverse triangle, $\bV_k$ and $\sfU_k$ term cancel)}\\
        & \leq \frac{1}{2} (\kLc + \kLh) \|\btilSx_k\|^2\\
        % & \leq \frac{1}{2} (\kLc + \kLh) \|\btilS_k\|^2\\
        & \leq  \frac{1}{2} (\kLc + \kLh) \Delta_k^2
    \end{align}
where the last line follows from $\|\btilSx_k\| \leq \Delta_k$. 

    Next we can define the difference in the barrier term:
    \begin{align}
        \delta V_k &:= \left |
        \sum^{\pI}_{i=1}\ln \left ( [\bV_k]_i + [\bV_k]_i [\btilSv_k]_i\right ) - \bone^\top \btilSv_k + \frac{1}{2}  \|\btilSv_k\|^2- \sum_{i=1}^{\pI}  \ln V_{k,i} \right|\notag\\
        &\le \left |\sum_{i=1}^{\pI} \big(\ln \left ( [\bV_k]_i + [\bV_k]_i [\btilSv_k]_i\right )  - \ln V_{k,i} - [\btilSv_k]_i\big)\right| + \frac{1}{2} \|\btilSv_k\|^2.\label{eq: barrier diff}
    \end{align}
    Note the following useful property of logs \cite[Eq.~(4.4)]{fang2026}: for any $u >0$ and $u' \geq - a u$, where $a \in (0,1)$ we have 
      \[
    | \ln (u + u') - \ln (u) - \frac{u'}{u}| \leq \frac{1}{1- a} \left(\frac{u'}{u} \right)^2.
    \]
    Setting $u = [\bV_k]_i>0$ and $u' = [\bV_k]_i [\btilSv_k]_i\geq -\ab u$ which holds by the fraction-to-the-boundary rule, we can bound \eqref{eq: barrier diff} % 
    \begin{align*}
          \delta V_k  & \leq \frac{1}{(1-\ab)} \sum^{\pI}_{i=1} \left (\frac{[\bV_k]_i [\btilSv_k]_i}{[\bV_k]_i}\right)^2 + \frac{1}{2} \|\btilSv_k\|^2\\
          & \leq \frac{1}{(1-\ab)} \sum^{\pI}_{i=1} \left ( [\btilSv_k]_i \right )^2+\frac{1}{2} \|\btilSv_k\|^2\\
          & \leq  \frac{1}{(1-\ab)}  \| \btilSv_k\|^2+\frac{1}{2} \|\btilSv_k\|^2\\
          & \leq \left (\frac{1}{(1-\ab)} +\frac{1}{2}\right)\Delta_k^2.
    \end{align*}
    Now note that 
    \begin{align*}
        |\Phis_k - \Ms_k | &\leq|\Fbar_k^{\mathrm{s}} - Q_k^{\mathrm{s}} | + \varsigma_k \delta\bcB_k + \theta_k \delta V_k\\
        & \leq|\Fbar_k^{\mathrm{s}} - Q_k^{\mathrm{s}} | + \varsigma_k \delta\bcB_k + \theta_0 \delta V_k\\
        & \leq  (\kmfe + \kflm) \Delta_k^2\\&\quad  + \frac{\varsigma_k}{2} (\kLc + \kLh) \Delta_k^2 + \theta_0\left(\frac{1}{(1-\ab)} +\frac{1}{2}\right)\Delta_k^2.
    \end{align*}
    Letting $\ke$ as defined completes the proof. 
\qed
\end{proof}

\begin{proof}[of Lemma~\ref{lem: bound mn large V}]

Recall by Assumption~\ref{as: ineq norm cauchy} we have 
\[
    \mnq_k - \mnn_k  \geq \frac{\kncr\| (\sfAB_k)^\top \bcB_k \| }{2\|\bcB_k\|}\min \left \{ \an \Delta_k, \an \ab, \frac{\| (\sfAB_k)^\top \bcB_k \|}{\| \sfAB_k \|^2}\right \}.
\]
We can bound
\begin{align*}
\| (\sfAB_k)^\top \bcB_k \| & = \left \|\begin{pmatrix}
    \sfA_k^\top \bc_k + \sfJ_k^\top(\bh_k + \bV_k)\\ \sfU_k(\bh_k + \bV_k)
\end{pmatrix}\right \| \geq \|\sfU_k(\bh_k + \bV_k) \|.
\end{align*}
Let $i_k$ be the index of $\bV_k$ such that $[\bV_k]_{i_k} = \|\bV_k\|_\infty$.
By reverse triangle inequality we have that 
\begin{align*}
    | [\bh_k]_{i_k} + [\bV_k]_{i_k}| &\geq \left || [\bV_k]_{i_k}|-| [\bh_k]_{i_k}|\right|\\
    &\geq| [\bV_k]_{i_k}|-| [\bh_k]_{i_k}| \\
    &\geq \| \bV_k\|_\infty - \kuh,
\end{align*}
since we have $|[\bh_k]_{i_k}|\leq \|\bh_k\| \leq \kuh$. Now since $\kbV \geq 2 \kuh$ and we enforce $\|\bV_k\|_\infty> \kbV$. Then we have 
\begin{align*}
\frac{\|\bV_k\|_\infty}{2} &> \kuh\\
-\frac{\|\bV_k\|_\infty}{2} &\leq - \kuh\\
\|\bV_k\|_\infty-\frac{\|\bV_k\|_\infty}{2}   & \leq \|\bV_k\|_\infty - \kuh \\
\frac{\|\bV_k\|_\infty}{2} &\leq \|\bV_k\|_\infty - \kuh.
\end{align*}
So, 
\begin{align}
    \| (\sfAB_k)^\top \bcB_k \|&\geq \|\sfU_k(\bh_k + \bV_k) \| \geq [\bV_k]_{i_k} | [\bh_k]_{i_k} + [\bV_k]_{i_k}| \geq%\|\bV_k\|_\infty \frac{\|\bV_k\|_\infty}{2} = 
    \frac{\|\bV_k\|^2_\infty}{2}\label{eq: large V cauchy 1}
\end{align}
Next we have 
\begin{align*}
    \|\bcB_k\| &= \left \| \begin{pmatrix}
        \bc_k\\ \bh_k + \bV_k
    \end{pmatrix}\right \| \leq \|\bc_k\| + \|\bh_k\| + \|\bV_k\|\leq \kuc + \kuh + \sqrt{\pI}\|\bV_k\|_\infty,
\end{align*}
since $\|\bV_k\|_2 \leq \sqrt{\pI}\|\bV_k\|_\infty$. Since $\|\bV_k\|_\infty > \kbV \geq \kuc + \kuh$ we get 
\[
  \|\bcB_k\| \leq (1+ \sqrt{\pI})\|\bV_k\|_\infty.
\]
So,
\begin{equation}\label{eq: large V cauchy 2}
\frac{ \| (\sfAB_k)^\top \bcB_k \|}{2 \|\bcB_k\|} \geq \frac{\|\bV_k\|_\infty}{4(1+ \sqrt{\pI})}.
\end{equation}

Next, note that 
\begin{equation}\label{eq: bound R decomp 1}
    \sfAB_k = \begin{bmatrix}
        \sfA_k& 0 \\\sfJ_k & \sfU_k
    \end{bmatrix} = \begin{bmatrix}
        \sfA_k& 0 \\\sfJ_k & 0
    \end{bmatrix}+ \begin{bmatrix}
        0& 0 \\0 & \sfU_k
    \end{bmatrix}
\end{equation}
Then by the triangle inequality 
\begin{equation}\label{eq: bound R decomp 2}
    \| \sfAB_k\| \leq \left \| 
    \begin{bmatrix}
        \sfA_k& 0 \\\sfJ_k & 0
    \end{bmatrix}
    \right \| + \left \| 
    \begin{bmatrix}
        0& 0 \\0 & \sfU_k
    \end{bmatrix}
    \right \| \leq \left \| 
    \begin{bmatrix}
       \sfA_k\\\sfJ_k
    \end{bmatrix}
    \right \| + \| \sfU_k\|,%\notag
\end{equation}
since zero-column padding does not affect the $\ell_2$ norm.  %. 
Since $\sfU_k$ is a diagonal matrix we have $\|\sfU_k\|_2 = \|\bV_k\|_\infty$ and thus
\[
 \| \sfAB_k\| \leq \sqrt{\kuA^2 + \kuJ^2} + \|\bV_k\|_\infty \leq 2\|\bV_k\|_\infty,
\]
since $\|\bV_k\|_\infty > \kbV \geq \sqrt{\kuA^2 + \kuJ^2}$. This combined with \eqref{eq: large V cauchy 1} means
\begin{equation}\label{eq: large V cauchy 3}
\frac{\| (\sfAB_k)^\top \bcB_k \|}{\| \sfAB_k\|^2} \geq \frac{\frac{1}{2}\|\bV_k\|_\infty^2}{4\|\bV_k\|^2_\infty} = \frac{1}{8}. 
\end{equation}
Looking back at the Cauchy bound for the normal model using \eqref{eq: large V cauchy 2} and \eqref{eq: large V cauchy 3} it becomes 
\begin{equation}
     \mnq_k - \mnn_k \geq \frac{\kncr\|\bV_k\|_\infty }{4(1+ \sqrt{\pI})}\Delta_k\min \left \{ \an, \frac{\an \ab}{\Delta_\mathrm{max}}, \frac{1}{8\Delta_\mathrm{max}}\right \},
\end{equation}
using the fact that 
\[
\an \ab \geq \frac{\an \ab}{\Delta_\mathrm{max}} \Delta_k \quad \text{and} \quad \frac{1}{8 }\geq \frac{1}{8\Delta_\mathrm{max}} \Delta_k.
\]
Since $ \|\bV_k\|_\infty> \kbV $ we have 
\begin{align*}
\mnq_k - \mnn_k &\geq \frac{\kncr\kbV }{4(1+ \sqrt{\pI})}\Delta_k\min \left \{ \an , \frac{\an \ab}{\Delta_\mathrm{max}}, \frac{1}{8\Delta_\mathrm{max}}\right \}\\
& \geq \frac{\kncr\kbV }{4(1+ \sqrt{\pI})\Delta_\mathrm{max}}\Delta^2_k\min \left \{ \an, \frac{\an \ab}{\Delta_\mathrm{max}}, \frac{1}{8\Delta_\mathrm{max}}\right \}
\end{align*}
since $\Delta_k \geq \frac{\Delta_k^2}{\Delta_\mathrm{max}}$. Finally since we require
\begin{align*}
\Mq_k - \Ms_k &\geq \ap \varsigma_k(\mnq_k - \mnn_k )\\
&\geq\frac{\kncr\kbV  \ap \varsigma_0 }{4(1+ \sqrt{\pI})\Delta_\mathrm{max}}\Delta^2_k\min \left \{ \an, \frac{\an \ab}{\Delta_\mathrm{max}}, \frac{1}{8\Delta_\mathrm{max}}\right \}= \kmlv \Delta_k^2.
\end{align*}
\qed
\end{proof}

\begin{proof}[of Lemma~\ref{lem: bound sn small V}]
This result is trivially true if $\bcB_k = 0$ as we must therefore have $\bsn_k=0$ and $\mnq_k = \mnn_k$ by Assumption~\ref{as: ineq null decomp}. So assume $\bcB_k \neq 0$. First note that by the decomposition from \eqref{eq: bound R decomp 1} and \eqref{eq: bound R decomp 2} and since $\|\sfU_k\| \leq \| \bV_k\|_\infty \leq \kbV $ (because $\sfU_k$ is a diagonal matrix) we can bound
\begin{equation}\label{eq: bound R litte V}
    \|\sfAB_k\| \leq \sqrt{\kuA^2+ \kuJ^2} + \kbV := \kABmaxhat.
\end{equation}
We then examine the normal reduction depending on which portion of the normal Cauchy bound is active. Case 1 ($\Delta_k$ the smallest): suppose 
\[\an \Delta_k \leq \min \{ \an \ab, \frac{\kABmin}{\kABmaxhat^2}\|\bcB_k\|\}. 
\]
Then using our Cauchy bound from Assumption~\ref{as: ineq norm cauchy} and our lower bound on $\sfAB_k$ from Assumption~\ref{as: ineq bounded R} our bound becomes
\begin{equation}\label{eq: n cauchy 1}
  \mnq_k - \mnn_k \geq \frac{\kncr\kABmin}{2} \an\Delta_k  \geq  \frac{\kncr\kABmin}{2} \| \bsn_k \|,
\end{equation}
where the last line follows from our constraint $\|\bsn_k \| \leq \an \Delta_k$ \eqref{eq:normal tr}. 

Case 2 ($\bcB_k$ smallest): suppose
\[ \frac{\kABmin}{\kABmaxhat^2}\|\bcB_k\| \leq \min \{ \an \Delta_k, \an \ab\}
\]
We then have by Assumption~\ref{as: ineq norm cauchy}
\begin{align*}
   \mnq_k - \mnn_k& \geq \frac{\kncr\kABmin}{2} \left( \frac{\kABmin}{\kABmaxhat^2}\|\bcB_k\| \right).
\end{align*}
Our normal step decomposition \eqref{eq: ineq normal decomp} along with our Assumption~\ref{as: ineq null decomp} allows us to write 
\begin{align}\label{eq: ub normal}
 \|\bsn_k \| &=  \| (\sfAB_k)^\top \bsnR_k +  \sfABN_k\bsnN_k\|\\
  &\leq \| (\sfAB_k)^\top \| \|\bsnR_k\| + \| \sfABN_k\| \|\bsnN_k\| \\
    & \leq (\kABmaxhat+ \knsd) \| \bsnR_k\|.
\end{align}
Because $\bsn_k$ reduces the normal model we have $\| \bcB_k + \sfAB_k \bsn_k \| \leq \| \bcB_k \| $. We can then write
\begin{align*}
\|\sfAB_k \bsn_k \|& =\| \bcB_k + \sfAB_k \bsn_k - \bcB_k\|\\
 \| \sfAB_k \bsn_k \| & \leq \| \bcB_k + \sfAB_k \bsn_k\| + \| \bcB_k\|\\
     \| \sfAB_k \bsn_k \| &\leq 2 \| \bcB_k \|.
\end{align*}
Then using our step decomposition \eqref{eq: ineq normal decomp} and multiplying by $\sfAB_k$ we have 
\begin{align*}
    \sfAB_k\bsn_k &= \sfAB_k (\sfAB_k)^\top \bsnR_k + \sfAB_k \sfABN_k \bsnN_k\\
    & = \sfAB_k (\sfAB_k)^\top \bsnR_k ,
\end{align*}
since $\sfABN_k$ spans the null-space of $\sfAB_k$. Then our previous bound becomes
\begin{align*}
     \| \sfAB_k (\sfAB_k)^\top \bsnR_k\| &\leq   2 \| \bcB_k \|\\
     \kABmin^2 \|\bsnR_k\|& \leq 2 \| \bcB_k \|.
\end{align*}
We can then replace in \eqref{eq: ub normal}
\begin{align*}
    \|\bsn_k \|  \leq2 \frac{\kABmaxhat+ \knsd }{\kABmin^2} \|\bcB_k\|
\end{align*}
or equivalently $\|\bcB_k \| \geq \frac{\kABmin^2}{2 (\kABmaxhat+ \knsd )} \| \bsn_k\| $ and we have the bound 
\begin{equation}
     \mnq_k - \mnn_k \geq  \frac{\kncr\kABmin^4}{4 \kABmaxhat^2(\kABmaxhat+ \knsd )} \| \bsn_k\|. \label{eq: n cauchy 2}
\end{equation}

Case 3 ($\ab$ smallest): suppose
\[\an \ab \leq \min \{\an\Delta_k, \frac{\kABmin}{\kABmaxhat^2} \|\bcB_k\|\}. \]
This means 
\[
  \mnq_k - \mnn_k \geq   \frac{\kncr\kABmin}{2} \an \ab.
\]
Again by our constraint $\| \bsn_k \| \leq \an\Delta_k$ \eqref{eq:normal tr} we can bound
\begin{align*}
     \frac{\ab}{\Delta_\mathrm{max}} \|\bsn_k \| \leq \an \ab,
\end{align*}
so our Cauchy bound becomes 
\begin{equation}
    \mnq_k - \mnn_k \geq   \frac{\kncr\kABmin \ab}{2\Delta_\mathrm{max}} \|\bsn_k\|. \label{eq: n cauchy 3}
\end{equation}
Combining \eqref{eq: n cauchy 1}, \eqref{eq: n cauchy 2}, and \eqref{eq: n cauchy 3} and letting $\kbonhat$ as defined in the Lemma as well as noting $\mnq_k - \mnn_k = \|\bcB_k\| - \| \bcB_k+ \sfAB_k \bsn_k\| \leq \|\bcB_k\|$ completes the proof. 
\qed
\end{proof}

\begin{proof}[of Lemma~\ref{lem: bound M small V}]
    Note the following decomposition of the interpolation model $Q_k$ after taking the normal step $\bsn_k = (\bsnx_k; \bsnv_k) $:
\begin{equation}\label{eq: Qn decomp}
    \Qq_k - \Qn_k := Q_k(\bX_k) - Q_k(\bX_k + \bsnx_k) = -\bG_k^\top \bsnx_k - \frac{1}{2}(\bsnx_k)^\top \sfH_k \bsnx_k.
\end{equation}
We also decompose the reduction in the barrier contribution as
\begin{equation}\label{eq: Bk decomp}
    \mbaq_k - \mban_k := \mba_k(\bm{0}) - \mba_k(\bsnv_k) = \theta_k \bone^\top\bsnv_k - \frac{1}{2}\theta_k \|\bsnv_k\|^2, 
\end{equation}
since $(\bsnv_k)^\top\bsnv_k = \|\bsnv_k\|^2$ and the $\sum_{i=1}^{\pI} \ln V_{k,i}$ terms cancel. 
    % As long as Lemma \ref{lemma: WSC lemma 2}  holds and we still have
    % \[
    % M^0_k-M^s_k = \Mtq_k - \Mtt_k + \varsigma_k(\mnq_k - \mnn_k) + (Q^0_k - Q^n_k)
    % \]
    % this Lemma holds. 
    Let $\Omega_0$ be the null set of Theorem~\ref{th: ineq grad est accuracy}. Fix $\omega\notin\Omega_0$ and drop it for ease of exposition; let $K$ be large enough that $\|\bG_k - \nabla f_k\|\le \kmge\Delta_k$ for all $k\ge K$. Take any $k\ge K$ with $\|\bV_k\|_\infty \leq \kbV$. Then by the triangle inequality
    \begin{align*}
        \| \bG_k\| & \leq \|\bG_k - \nabla f_k \| + \|\nabla f_k \|  \leq \kmge \Delta_k + \kug  \leq \kmge \Delta_\mathrm{max} + \kug. 
    \end{align*}
Then using the decomposition in \eqref{eq: Qn decomp} along with Theorem~\ref{th: ineq grad est accuracy} and Assumption~\ref{as: ineq bounded H} and noting $\|\bsnx_k\| \leq \|\bsn_k\|$ we have 
    \begin{equation}\label{eq: Qn bound 1}
        \Qq_k - \Qn_k \geq - (\kmge\Delta_\mathrm{max} + \kug) \| \bsn_k\| - \frac{1}{2}\kuH\|\bsn_k\|^2. 
    \end{equation}
    By Lemma \ref{lem: bound sn small V} we have $\|\bsn_k\| \leq    1/\kbonhat \|\bcB_k\|$ and 
    \begin{align*}
          \|\bcB_k\| &= \left \| \begin{pmatrix}
        \bc_k\\ \bh_k + \bV_k
    \end{pmatrix}\right \|\\
    & \leq \|\bc_k\| + \|\bh_k\| + \|\bV_k\|\\
    &\leq \kuc + \kuh + \sqrt{\pI}\|\bV_k\|_\infty\\
    & \leq  \kuc + \kuh + \sqrt{\pI} \kbV.
    \end{align*}
Combining this with \eqref{eq: Qn bound 1}
    \begin{align}
          \Qq_k - \Qn_k &\geq - (\kmge\Delta_\mathrm{max} + \kug) \| \bsn_k\| - \frac{\kuH(\kuc+\kuh +  \sqrt{\pI} \kbV)}{2\kbonhat} \|\bsn_k\|\notag\\
          &\geq -\left ( \kmge\Delta_\mathrm{max} + \kug + \frac{\kuH(\kuc+\kuh +  \sqrt{\pI} \kbV)}{2\kbonhat}   \right ) \|\bsn_k\|.\label{eq: Qn bound}
    \end{align}
Note that since $\theta_k$ is decreasing we have by Cauchy-Schwarz 
\begin{align*}
   \theta_k \bone^\top\bsnv_k &\geq - \theta_k\|\bone\| \| \bsnv_k \|  \geq- \theta_0 \sqrt{\pI}\|\bsnv_k\|.
\end{align*}
Since $\|\bsnv_k\| \leq \|\bsn_k\|$ and using our decomposition \eqref{eq: Bk decomp}, again Lemma \ref{lem: bound sn small V} we have 
    \begin{align}
    \mbaq_k - \mban_k& = \theta_k\bone^\top \bsnv_k - \frac{1}{2}\theta_k \| \bsnv_k\|^2\notag\\ &\geq - \theta_0 \sqrt{\pI} \| \bsn_k \|- \frac{1}{2}\theta_0 \|\bsn_k\|^2\notag\\
    & \geq -\theta_0 \sqrt{\pI} \| \bsn_k \|- \frac{\theta_0(\kuc+ \kuh +  \sqrt{\pI} \kbV)}{2\kbonhat} \|\bsn_k\|\\
    & \geq - \left (\theta_0 \sqrt{\pI} +  \frac{\theta_0(\kuc+ \kuh +  \sqrt{\pI} \kbV)}{2\kbonhat}\right )\|\bsn_k\|.\label{eq: Bk bound}
    \end{align}
    So combining \eqref{eq: Qn bound} and \eqref{eq: Bk bound}, 
    \begin{align*}
        &\Qq_k - \Qn_k + (\mbaq_k - \mban_k) \\
        &\qquad\geq -\left ( \kmge\Delta_\mathrm{max} + \kug + \theta_0 \sqrt{\pI} + \frac{(\kuc+\kuh +  \sqrt{\pI} \kbV) (\kuH+\theta_0)}{2\kbonhat} \right) \|\bsn_k\|\\
         &\qquad \geq - \kmtnhat (\mnq_k - \mnn_k),
    \end{align*}
    where the last line follows from Lemma \ref{lem: bound sn small V} and the definition of $\kmtnhat$. Finally using the decomposition in \eqref{eq: merit decomp} we have 
    \[
    \Mq_k - \Ms_k \geq \Mtq_k - \Mtt_k + \varsigma_k (\mnq_k - \mnn_k) - \kmtnhat (\mnq_k - \mnn_k),
    \]
    which completes the proof. 
    
\qed
\end{proof}

\begin{proof}[of Lemma~\ref{lem: bound M by Mt small V}]
    Let $\Omega_0$ be the null set of Lemma~\ref{lem: bound M small V}. Fix $\omega\notin\Omega_0$ and drop it for ease of exposition; let $K$ be large enough that the inequality of Lemma~\ref{lem: bound M small V} holds for all $k\ge K$ with $\|\bV_k\|_\infty \leq \kbV$. Take such a $k$. Then
    \[
\Mq_k - \Ms_k \geq \Mtq_k - \Mtt_k + (\varsigma_k - \kmtnhat)(\mnq_k - \mnn_k).
    \]
    Consider two cases, the first where $\varsigma_k \geq \kmtnhat$. Then 
    \begin{align*}
        \varsigma_k - \kmtnhat &\geq 0\\
        (\varsigma_k - \kmtnhat ) (\mnq_k- \mnn_k) & \geq 0,
    \end{align*}
    and then clearly 
    \[
    \Mq_k - \Ms_k \geq \Mtq_k - \Mtt_k,
    \]
    and letting $\kmtbhat \leq 1$ we have 
    \[
    \Mq_k - \Ms_k \geq \kmtbhat (\Mtq_k - \Mtt_k).
    \]
    Otherwise assume $\varsigma_k < \kmtnhat$. We can rearrange our penalty update requirement \eqref{eq: byrd simga update} to be 
    \[
    \mnq_k - \mnn_k \leq \frac{\Mq_k - \Ms_k}{\ap \varsigma_k},
    \]
    since $\varsigma_k >0$. Then we have 
    \begin{align*}
         \Mq_k - \Ms_k &\geq \Mtq_k - \Mtt_k + (\varsigma_k - \kmtnhat)(\mnq_k - \mnn_k)\\
         & \geq \Mtq_k - \Mtt_k - ( \kmtnhat - \varsigma_k)(\mnq_k - \mnn_k)\\
         & \geq \Mtq_k - \Mtt_k - ( \kmtnhat - \varsigma_k) \frac{\Mq_k - \Ms_k}{\ap \varsigma_k}\\
          \Mq_k - \Ms_k + \frac{\kmtnhat - \varsigma_k}{\ap \varsigma_k}( \Mq_k - \Ms_k)& \geq  \Mtq_k - \Mtt_k\\
         ( \Mq_k - \Ms_k) \left ( 1 +\frac{\kmtnhat - \varsigma_k}{\ap \varsigma_k}\right ) &\geq \Mtq_k - \Mtt_k  .
    \end{align*}
    Since 
    \begin{align*}
        1 +\frac{\kmtnhat - \varsigma_k}{\ap \varsigma_k} & = \frac{\ap \varsigma_k+\kmtnhat - \varsigma_k}{\ap \varsigma_k} = \frac{\kmtnhat - (1-\ap)\varsigma_k}{\ap \varsigma_k},
    \end{align*}
    this becomes 
    \begin{align*}
        ( \Mq_k - \Ms_k) \frac{\kmtnhat - (1-\ap)\varsigma_k}{\ap \varsigma_k} & \geq \Mtq_k - \Mtt_k \\
        \Mq_k - \Ms_k & \geq \frac{\ap \varsigma_k}{\kmtnhat - (1-\ap)\varsigma_k}(\Mtq_k - \Mtt_k ).
    \end{align*}
    Since $(1-\ap)\varsigma_k \geq 0$ and $\Mtq_k - \Mtt_k\ge0$ by Assumption~\ref{as: ineq tan cauchy}, we have that 
    \[
    \kmtnhat - (1-\ap)\varsigma_k \leq \kmtnhat.
    \]
   Combined with the fact that $\varsigma_k \geq \varsigma_0$ we get
    \begin{align*}
      \Mq_k - \Ms_k &\geq \frac{\ap \varsigma_0}{\kmtnhat}(\Mtq_k - \Mtt_k )  \geq \kmtbhat(\Mtq_k - \Mtt_k ),
    \end{align*}
    which proves the Lemma. 
\qed
\end{proof}

\begin{proof}[of Lemma~\ref{lem: bound M successful small V}]
    Let $\Omega_0$ be the null set of Lemma~\ref{lem: bound M by Mt small V}. Fix $\omega\notin\Omega_0$ and drop it for ease of exposition; let $K$ be large enough that $\Mq_k- \Ms_k \ge \kmtbhat(\Mtq_k - \Mtt_k)$ for all $k\ge K$ with $\|\bV_k\|_\infty \leq \kbV$. Take $k\ge K$ with $k \in \mcS$. If $\|\bV_k\|_\infty > \kbV$, the claim is Lemma~\ref{lem: bound mn large V}, so suppose that $\|\bV_k\|_\infty \leq \kbV$. Since $k$ is successful, from our criticality requirement (Alg~\ref{alg: sqp} Line \ref{alg line: crit}) we know
    \[
    \|(\sfABN_k)^\top \bGB_k\| + \|\bcB_k\| \geq \mu \Delta_{k}.
    \]
    Define 
    \[
    \krcthat := \frac{\mu}{2 \left ( 1+ \frac{\kuHB}{\kbonhat}\right )}.
    \]
    Now suppose the constraint residual is relatively large with 
    \[
    \|\bcB_k\| \geq \krcthat \Delta_{k}.
    \]
    By Assumption~\ref{as: ineq bounded R} we have 
    \[
    \| (\sfAB_k)^\top \bcB_k\| \geq \kABmin \|\bcB_k\|,
    \]
    which implies
    \[
    \frac{ \| (\sfAB_k)^\top \bcB_k\| }{\|\bcB_k\|}\geq \kABmin.
    \]
    Since $\|\bV_k\|_\infty \leq \kbV$ we also have 
    \[
    \frac{\| (\sfAB_k)^\top \bcB_k\| }{\|\sfAB_k\|^2} \geq \frac{\kABmin \|\bcB_k\|}{\kABmaxhat^2}.
    \]
    Combining this with our Cauchy bound from Assumption~\ref{as: ineq norm cauchy} we have 
    \begin{align*}
     \mnq_k- \mnn_k &\geq \frac{\kncr\| (\sfAB_k)^\top \bcB_k \| }{2\|\bcB_k\|}\min \left \{ \an \Delta_{k}, \an \ab, \frac{\| (\sfAB_k)^\top \bcB_k \|}{\| \sfAB_k \|^2}\right \}\\
     & \geq \frac{\kncr\kABmin}{2}\min \left \{ \an\Delta_{k}, \an \ab, \frac{\kABmin \| \bcB_k\|}{\kABmaxhat^2}\right \}\\
     & \geq \frac{\kncr\kABmin}{2}\min \left \{ \an \Delta_{k}, \an \ab, \frac{\kABmin \krcthat}{\kABmaxhat^2} \Delta_{k}\right \},
     \end{align*}
    where the last line follows from $ \|\bcB_k\| \geq \krcthat \Delta_{k}$. Since 
    \[
    \an \ab \geq \frac{\an \ab}{\Delta_\mathrm{max}}\Delta_{k},
    \]
    we can transform the bound to 
    \begin{align*}
         \mnq_k- \mnn_k & \geq \frac{\kncr\kABmin}{2}\Delta_{k}\min \left \{ \an, \frac{\an \ab}{\Delta_\mathrm{max}}, \frac{\kABmin \krcthat}{\kABmaxhat^2} \right \}  \geq \knmr \Delta_{k},
    \end{align*}
    where 
    \[
    \knmr : = \frac{\kncr\kABmin}{2}\min \left \{ \an, \frac{\an \ab}{\Delta_\mathrm{max}}, \frac{\kABmin \krcthat}{\kABmaxhat^2} \right \}.
    \]
    Then by \eqref{eq: byrd simga update} and Alg~\ref{alg: sqp} Line~\ref{alg line: update nu} we have 
    \begin{align*}
        \Mq_k - \Ms_k &\geq \ap \varsigma_{k} \left ( \mnq_k - \mnn_k\right)\\
        & \geq \ap \varsigma_0 \knmr \Delta_{k}\\
        & \geq \frac{ \ap \varsigma_0 \knmr}{\Delta_\mathrm{max}}\Delta_k^2\\
        & \geq \kmav \Delta_k^2.
    \end{align*}
    Now suppose the constraint residual is relatively small with 
    \[
    \|\bcB_k\| < \krcthat \Delta_{k}.
    \]
    Again since $k$ is successful we have 
    \begin{align}%\notag
         \|(\sfABN_k)^\top \bGB_k\| + \|\bcB_k\| &\geq \mu \Delta_{k} \quad \Rightarrow \quad
          \|(\sfABN_k)^\top \bGB_k\|   \geq  \mu \Delta_{k} - \|\bcB_k\| > (\mu - \krcthat)\Delta_{k}.\label{eq: success G crit bound}
    \end{align}
    Using Assumption~\ref{as: ortho Z} we have
    \begin{align*}
        \|\bGBN_k\| & = \|(\sfABN_k)^\top ( \bGB_k + \sfHB_k \bsn_k)\|\\
        & \geq\| (\sfABN_k)^\top \bGB_k\| - \| (\sfABN_k)^\top \sfHB_k \bsn_k\| \quad \text{(reverse triangle)}\\
        & \geq  \| (\sfABN_k)^\top \bGB_k\| -  \| \sfABN_k\| \|\sfHB_k\| \|\bsn_k\|\quad \\
        & \geq \| (\sfABN_k)^\top \bGB_k\| - \kuHB\| \bsn_k\|\quad\quad \quad\text{($\|\sfABN_k\| = 1$)}.
    \end{align*}
    From Lemma~\ref{lem: bound sn small V}  we have 
    \begin{align*}
        \|\bsn_k\| &\leq \frac{\|\bcB_k\|}{\kbonhat}  < \frac{\krcthat}{\kbonhat}\Delta_k,
    \end{align*}
    where the last line follows from our assumption that $  \|\bcB_k\| < \krcthat \Delta_{k}$. So our bound becomes
    \begin{align*}
         \|\bGBN_k\| &\geq \| (\sfABN_k)^\top \bGB_k\| - \frac{\kuHB\krcthat}{\kbonhat}\Delta_k\\
         & \geq (\mu - \krcthat)\Delta_{k} -  \frac{\kuHB\krcthat}{\kbonhat}\Delta_k \quad \text{(from \eqref{eq: success G crit bound})}\\
         & \geq \left ( \mu - \krcthat\left ( 1 + \frac{\kuHB}{\kbonhat}\right)\right)\Delta_k\\
         & \geq \frac{\mu}{2}\Delta_k,
    \end{align*}
    where the last line follows from the definition of $\krcthat$. Then by our Cauchy reduction in Assumption~\ref{as: ineq tan cauchy} we have the bound 
    \begin{align*}
         \Mtq_k - \Mtt_k &\geq \frac{\ktcr}{2} \| \bGBN_k \| \min \left \{ \atg\Delta_k, \atg\ab , \frac{\| \bGBN_k\|}{\| \sfHBN_k\|} \right \}\\
         & \geq \frac{\ktcr \mu \Delta_k}{4} \min \left \{ \atg\Delta_k, \atg\ab , \frac{\mu\Delta_k}{2\kuHB} \right \}\\
         & \geq \frac{\ktcr \mu \Delta_k}{4} \Delta_k \min \left \{ \atg, \frac{\atg\ab}{\Delta_\mathrm{max}} , \frac{\mu}{2\kuHB} \right \}\\
         & \geq \ktmr \Delta_k^2,
    \end{align*}
    for 
    \[
    \ktmr := \frac{\ktcr \mu}{4} \min \left \{ \atg, \frac{\atg\ab}{\Delta_\mathrm{max}} , \frac{\mu}{2\kuHB} \right \}.
    \]
    Then by Lemma~\ref{lem: bound M by Mt small V} we have 
    \begin{align*}
        \Mq_k- \Ms_k &\geq \kmtbhat(\Mtq_k - \Mtt_k)  \geq \kmtbhat \ktmr \Delta_k^2.
    \end{align*}
    Combining this with Lemma~\ref{lem: bound mn large V} for the $\|\bV_k\|_\infty > \kbV$ case and the definition of $\kmav$ completes the proof. 
\qed
\end{proof}

\begin{proof}[of Lemma~\ref{lem: bound successful Psi and error}]
    The first claim holds on every sample path and uses no accuracy result. Let $\{k_l\}$ be the sequence of all successful iterations. By our acceptance criteria (Alg~\ref{alg: sqp} Line \ref{alg line: crit}% 
    ) for any $k_l \in \mcS$ we have
    \begin{align*}
    \rho_{k_l} = \frac{\Phiq_{k_l}(\varsigma_{k_l}, \theta_{k_l}) - \Phis_{k_l}(\varsigma_{k_l}, \theta_{k_l})}{ \Mq_{k_l} - \Ms_{k_l}} &\geq \eta_1\\
    \Phiq_{k_l}(\varsigma_{k_l}, \theta_{k_l}) - \Phis_{k_l}(\varsigma_{k_l}, \theta_{k_l})&\geq(\Mq_{k_l} - \Ms_{k_l})\eta_1,
    \end{align*}
    which rearranging implies
    \begin{equation}\label{eq: bounded V 1}
      \Phis_{k_l}(\varsigma_{k_l}, \theta_{k_l}) \leq \Phiq_{k_l}(\varsigma_{k_l}, \theta_{k_l}) - \eta_1 ( \Mq_{k_l} - \Ms_{k_l}).
    \end{equation}
    Since the $k_l^{th}$ iteration was successful, the candidate $(\bm{X}_{k_l}^\mathrm{s},\bm{V}_{k_l}^\mathrm{s} )$ is accepted. Because $(\bX_k, \bV_k)$ does not change on unsuccessful iterations we know that for the next successful iteration $k_{l +1}$ we have $\bm{X}_{k_{l +1}} =\bm{X}_{k_l}^\mathrm{s}$ and $\bm{V}_{k_{l +1}} =\bm{V}_{k_l}^\mathrm{s}$ . So before updating $\varsigma_{k_{l+1}}$ and $\theta_{k_{l+1}}$ for the next successful iteration we have
    \[
    \Phiq_{k_{l+1}}(\varsigma_{k_l}, \theta_{k_l}) = \Phis_{k_l}(\varsigma_{k_l}, \theta_{k_l}) + \bar D_{k_l},
    \]
    Where $\bar D_{k_l} := \bar F_{k_{l + 1}} - \Fbar_{k_l}^{\mathrm{s}}$ defines the difference in sampling estimations of the point $\bm{X}_{k_l}^\mathrm{s}=\bm{X}_{k_{l+1}}$ between iterations $k_{l+1}$ and $k_l$. 
    So \eqref{eq: bounded V 1} becomes
    \begin{equation}
      \Phiq_{k_{l+1}}(\varsigma_{k_l}, \theta_{k_l}) \leq \Phiq_{k_l}(\varsigma_{k_l}, \theta_{k_l}) - \eta_1 ( \Mq_{k_l} - \Ms_{k_l}) + \bar D_{k_l}.
    \end{equation}
    Subtracting $\fmin$ from both sides and scaling by $\varsigma_{k_l}$ gives    
    \begin{equation}\label{eq: scaled successful bound}
    \Psi_{k_{l+1}} (\varsigma_{k_l}, \theta_{k_l}) \leq \Psi_{k_l}(\varsigma_{k_l}, \theta_{k_l}) - \eta_1\frac{ \Mq_{k_l} - \Ms_{k_l}} {\varsigma_{k_l}}+ \frac{\bar D_{k_l}}{\varsigma_{k_l}}. 
    \end{equation}
    Once we update $\varsigma_{k_{l+1}}$ and $\theta_{k_{l+1}}$ since 
    \[
    \Psi_{k_{l+1}} (\varsigma_{k_{l+1}}, \theta_{k_{l+1}})  = \Psi_{k_{l+1}}(\varsigma_{k_l}, \theta_{k_l}) +  \Psi_{k_{l+1}}(\varsigma_{k_{l+1}}, \theta_{k_{l+1}})- \Psi_{k_{l+1}}(\varsigma_{k_l}, \theta_{k_l}),
    \]
    $(A = B + (A-B))$, using \eqref{eq: scaled successful bound} we have
    \begin{align}
       \Psi_{k_{l+1}} (\varsigma_{k_{l+1}}, \theta_{k_{l+1}}) \leq{}& \Psi_{k_l}(\varsigma_{k_l}, \theta_{k_l}) - \eta_1\frac{ \Mq_{k_l} - \Ms_{k_l}}{\varsigma_{k_l}}+ \frac{\bar D_{k_l}}{\varsigma_{k_l}} \notag\\
       &+ \Psi_{k_{l+1}} (\varsigma_{k_{l+1}}, \theta_{k_{l+1}})- \Psi_{k_{l+1}}(\varsigma_{k_l}, \theta_{k_l}).  \label{eq: bounded V 2}
    \end{align}
    Let $L_k := \sum_{i=1}^{\pI} \ln V_{k,i}.$ Then 
    \begin{align*}
    &\Psi_{k_{l+1}} (\varsigma_{k_{l+1}}, \theta_{k_{l+1}})- \Psi_{k_{l+1}}(\varsigma_{k_l}, \theta_{k_l}) \\
    &\qquad= \frac{\bar F_{k_{l+1}} - \fmin -\theta_{k_{l+1}}L_{k_{l+1}}}{\varsigma_{k_{l+1}}} - \frac{\bar F_{k_{l+1}}-\fmin - \theta_{k_l}L_{k_{l+1}}}{\varsigma_{k_l}},
    \end{align*}
    since the $\|\bcB_{k_{l+1}}\|$ terms cancel. Adding and subtracting $\frac{\bar F_{k_{l+1}} - \fmin - \theta_{k_l}L_{k_{l+1}}}{\varsigma_{k_{l+1}}}$ to the right-hand side gives
    \begin{align*}
         &\Psi_{k_{l+1}} (\varsigma_{k_{l+1}}, \theta_{k_{l+1}})- \Psi_{k_{l+1}}(\varsigma_{k_l}, \theta_{k_l}) \\
         &\qquad=  \left ( \frac{1}{\varsigma_{k_{l+1}}}- \frac{1}{\varsigma_{k_l}}\right)( \bar F_{k_{l+1}} - \fmin - \theta_{k_l}L_{k_{l+1}}) + \frac{\theta_{k_l}- \theta_{k_{l+1}}}{\varsigma_{k_{l+1}}}L_{k_{l+1}}.
    \end{align*}
    So, substituting into \eqref{eq: bounded V 2} we have 
    \begin{align*}
    \Psi_{k_{l+1}} (\varsigma_{k_{l+1}}, \theta_{k_{l+1}}) \leq &\Psi_{k_l}(\varsigma_{k_l}, \theta_{k_l})+ \frac{ \bar D_{k_l}- \eta_1( \Mq_{k_l} - \Ms_{k_l})}{\varsigma_{k_l}} \\&+\left (\frac{1}{\varsigma_{k_{l+1}}} - \frac{1}{\varsigma_{k_l}}\right )\left ( \bar F_{k_{l+1}} - \fmin - \theta_{k_l}L_{k_{l+1}}\right) \\&+ \frac{\theta_{k_l} - \theta_{k_{l+1}} }{\varsigma_{k_{l+1}}}L_{k_{l+1}}.    \end{align*}

    For the second claim, let $\Omega_0$ be the null set of Theorem~\ref{th: ineq function est accuracy} for the given $\alpha$ and with $\kappa$ in place of $\kmfe$. Fix $\omega\notin\Omega_0$ and drop it for ease of exposition; let $K$ be large enough that $|\Fbar_k^i-f_k^i| \leq \kappa\Delta_k^\alpha$ for all $k\ge K$ and all $i\in\{0,1,\dots,2d,\mathrm{s}\}$, and take $k_l\ge K$.
    Then by Theorem~\ref{th: ineq function est accuracy} and adding and subtracting $f(\bm{X}_{k_{l+1}})$ along with the triangle inequality 
    \begin{align*}
    \bar D_{k_l} &\leq|\bar D_{k_l}|  \leq |\bar F_{k_{l + 1}} - f(\bm{X}_{k_{l+1}})|+| f(\bm{X}_{k_{l+1}})- \Fbar_{k_l}^{\mathrm{s}}| \leq \kappa (\Delta_{k_{l+1}}^\alpha+ \Delta_{k_l}^\alpha). 
    \end{align*}
    Between consecutive successful iterations, the radius can expand at most once so $\Delta_{k_{l+1}} \leq \trinc\Delta_{k_l} $ and
    \[
    |\bar D_{k_l}| \leq \kappa (1+ \trinc^\alpha)\Delta_{k_l}^\alpha.
    \]
\qed
\end{proof}

\begin{proof}[of Lemma~\ref{lem: V bounded}]

The slacks change only at successful iterations, so there is nothing to prove if there are finitely many of them. Otherwise, let $\{k_l\}$ be the sequence of successful iterations. Let $\Omega_0$ be the union of the null sets of Lemma~\ref{lem: bound M successful small V}, of Lemma~\ref{lem: bounded below Psi by V}, of Theorem~\ref{th: ineq function est accuracy} with $\alpha=0$, and of the second claim of Lemma~\ref{lem: bound successful Psi and error} with $\alpha=2$ and
\[
\kappa:=\frac{\eta_1\kmav}{2(1+\trinc^2)} .
\]
This choice is not circular: $\kmav$ is a deterministic constant, defined in Lemma~\ref{lem: bound M successful small V} with the fixed $\kmfe$, and Theorem~\ref{th: ineq function est accuracy} holds for every constant. Fix $\omega\notin\Omega_0$ and drop it for ease of exposition; let $K=k_{l_0}$ be a successful iteration large enough that the bounds of these four results hold for all $k\ge K$. Then, for every $j\ge l_0$, Lemma~\ref{lem: bound M successful small V} gives $\Mq_{k_j} - \Ms_{k_j} \geq \kmav \Delta_{k_j}^2$ regardless of the size of the slacks, and Lemma~\ref{lem: bound successful Psi and error} gives $\bar D_{k_j}\le\kappa(1+\trinc^2)\Delta_{k_j}^2=\frac{1}{2}\eta_1\kmav\Delta_{k_j}^2$, so that
\[
\bar D_{k_j}- \eta_1( \Mq_{k_j} - \Ms_{k_j})  \leq -\frac{\eta_1 \kmav}{2}\Delta_{k_j}^2 \leq 0 .
\]
The estimation error is thus absorbed by the model decrease at every successful iteration $k_j\ge K$. Take any $l>l_0$ and sum the inequality of Lemma~\ref{lem: bound successful Psi and error} over $j=l_0,\dots,l-1$, that is, over the successful iterations from $K$ up to the one that precedes $k_l$:
\begin{align}\label{eq: bounded V 3}
\Psi_{k_l} (\varsigma_{k_l}, \theta_{k_l}) \leq{}& \Psi_{K}(\varsigma_{K}, \theta_{K}) \notag\\
&+\sum_{j=l_0}^{l-1} \left (\frac{1}{\varsigma_{k_{j+1}}} - \frac{1}{\varsigma_{k_j}}\right )\left ( \bar F_{k_{j+1}} - \fmin - \theta_{k_j}L_{k_{j+1}}\right) \notag\\
&+\sum_{j=l_0}^{l-1} \frac{\theta_{k_j} - \theta_{k_{j+1}} }{\varsigma_{k_{j+1}}}L_{k_{j+1}}.
\end{align}
The subscripts in the sums are those of consecutive successful iterations, $k_j$ and $k_{j+1}$, and not $k$ and $k+1$: the penalty and barrier parameters also change at the unsuccessful iterations in between, and the incumbent is estimated anew at each of them.
By Theorem~\ref{th: ineq function est accuracy} with $\alpha=0$, $\bar F_{k_{j+1}} - \fmin \geq \bar F_{k_{j+1}} - f_{k_{j+1}}\ge - \kmfe$. Since $[\bV_k]_i\le\|\bV_k\|\le V_{\max,k}$, we also have, for $l_0\le j<l$,
\[
L_{k_{j+1}} \leq \pI \ln V_{\max,k_{j+1}}\le \pI\ln \max_{l_0\le t\le l}V_{\max,k_t}.
\]
The penalty parameters are nondecreasing and the barrier parameters are nonincreasing, so in \eqref{eq: bounded V 3} the factor $1/\varsigma_{k_{j+1}} - 1/\varsigma_{k_j}$ is nonpositive and the factor $(\theta_{k_j} - \theta_{k_{j+1}})/\varsigma_{k_{j+1}}$ is nonnegative. The $j$th terms of the two sums therefore add up to at most
\[
\kmfe\left (\frac{1}{\varsigma_{k_j}} - \frac{1}{\varsigma_{k_{j+1}}} \right)+\left(\frac{\theta_{k_j}}{\varsigma_{k_j}}- \frac{\theta_{k_{j+1}}}{\varsigma_{k_{j+1}}}\right)\pI\ln \max_{l_0\le t\le l}V_{\max,k_t},
\]
where we used \[\theta_{k_j}\big(\frac{1}{\varsigma_{k_j}} - \frac{1}{\varsigma_{k_{j+1}}}\big)+\frac{\theta_{k_j} - \theta_{k_{j+1}} }{\varsigma_{k_{j+1}}}=\frac{\theta_{k_j}}{\varsigma_{k_j}}- \frac{\theta_{k_{j+1}}}{\varsigma_{k_{j+1}}}.\] Both sums telescope, and $1/\varsigma_{K}- 1/\varsigma_{k_l} \leq 1/\varsigma_0$ and $\theta_{K}/\varsigma_{K}- \theta_{k_l}/\varsigma_{k_l} \leq \theta_0/\varsigma_0$. With $\kPsitwo=\theta_0\pI/\varsigma_0$ as in Lemma~\ref{lem: bounded below Psi by V} and
\[
C_{\Psi_K} : = \Psi_{K} (\varsigma_K, \theta_K) + \frac{\kmfe}{\varsigma_0},
\]
which depends on the sample path but not on $l$, we obtain
\begin{equation}\label{eq: Psi ub for bound V}
\Psi_{k_l} (\varsigma_{k_l}, \theta_{k_l}) \leq C_{\Psi_K} + \kPsitwo \ln \max_{l_0\le t\le l}V_{\max,k_t} .
\end{equation}
On the other hand, Lemma~\ref{lem: bounded below Psi by V} gives
\begin{equation}\label{eq: Psi lb for bound V}
\Psi_{k_l} (\varsigma_{k_l}, \theta_{k_l}) \geq\|\bV_{k_l}\| - \kPsione - \kPsitwo \ln V_{\max,k_l} .
\end{equation}
Now let $l>l_0$ be an index at which the norm of the slacks attains a new maximum larger than one, that is, $\|\bV_{k_l}\|=\max_{l_0\le t\le l}\|\bV_{k_t}\|>1$. At such an index both logarithms above equal $\ln\|\bV_{k_l}\|$, and \eqref{eq: Psi ub for bound V} and \eqref{eq: Psi lb for bound V} give
\[
\|\bV_{k_l}\| \leq C_{\Psi_K} + \kPsione + 2\kPsitwo \ln \|\bV_{k_l}\| .
\]
The first two terms on the right-hand side do not depend on $l$ and the last one grows only logarithmically, so this inequality bounds $\|\bV_{k_l}\|$ by a number that does not depend on $l$. If $\{\|\bV_{k_l}\|\}$ were unbounded, new maxima of arbitrarily large value would occur, which is a contradiction. Hence $\sup_k\|\bV_k\|<\infty$ for every $\omega\notin\Omega_0$, that is, with probability one, and the last claim holds with $\CuV:=\max\{1,\sup_{k}\|\bV_k\|\}$.
\qed
\end{proof}

\begin{proof}[of Lemma~\ref{cor: wsc cor 1}]
    
     Let $\Omega_0$ be the null set of Corollary~\ref{cor: WSC lemma 3}. Fix $\omega\notin\Omega_0$ and drop it for ease of exposition; let $K$ be large enough that the first inequality of Corollary~\ref{cor: WSC lemma 3} holds for all $k\ge K$, that is,
    \begin{align*}
         \Mq_k - \Ms_k  &\geq \Mtq_k - \Mtt_k+ (\varsigma_k - \kmtn)(\mnq_k - \mnn_k).
    \end{align*}
    By Assumption \ref{as: ineq tan cauchy} $\Mtq_k - \Mtt_k \geq 0$, so
    \begin{align*}
       \Mq_k - \Ms_k\geq (\varsigma_k - \kmtn)(\mnq_k - \mnn_k).
    \end{align*}
    Note that \eqref{eq: byrd simga update} then holds whenever $\varsigma_k \geq \frac{\kmtn}{1- \ap}$. Following Alg.~\ref{alg: sqp} Line \ref{alg line: update nu} either $\varsigma_k = \varsigma_{k-1}$ or $\varsigma_k \geq \varsigma_{k-1} + \max\{ (\tau_1 -1)\varsigma_0, \tau_2\}$, where the latter only occurs if $\varsigma_{k-1} <  \sigmac_k$. Moreover, by the decomposition \eqref{eq: merit decomp}, the first display above is the statement $(\Qq_k-\Qn_k)+(\mbaq_k-\mban_k)\ge-\kmtn(\mnq_k-\mnn_k)$; together with $\Mtq_k-\Mtt_k\ge0$ it shows that the second term in the definition of $\sigmac_k$ is at most $\kmtn/(1-\ap)$. Hence, for all $k\ge K$,
    \[
    \sigmac_k \leq \max \left \{ \frac{\kmtn}{1- \ap} , \sigmaxb\right \}.
    \]
    Each increase of the penalty parameter is by at least $\max\{ (\tau_1 -1)\varsigma_0, \tau_2\}>0$. After finitely many increases we therefore have $\varsigma_{k-1}  \geq \max \{ \kmtn/(1- \ap) , \sigmaxb \}\ge\sigmac_k$, and from then on $\varsigma_k$ remains unchanged. Given that $\{\varsigma_k\}$ is non-decreasing, this completes the proof, with $\sigmax:=\lim_{k\to\infty}\varsigma_k$.
\qed
\end{proof}

\begin{proof}[of Lemma~\ref{lem: wsc lemma 7}]

If there are finitely many successful iterations, then $\Delta_{k+1} = \trdec \Delta_{k}$ for all sufficiently large $k$ (Alg~\ref{alg: sqp} Line~\ref{alg line: reduce tr}) and $\Delta_k \to0$. Suppose there are infinitely many successful iterations $\{k_l\}$. Let $\Omega_0$ be the union of the null sets of Lemma~\ref{lem: V bounded}, Lemma~\ref{cor: wsc cor 1}, Lemma~\ref{lem: bound M successful small V}, Corollary~\ref{cor: lb Psi}, and of the second claim of Lemma~\ref{lem: bound successful Psi and error} with $\alpha=2$ and $\kappa=\eta_1\kmav/(2(1+\trinc^2))$, as in the proof of Lemma~\ref{lem: V bounded}. Fix $\omega\notin\Omega_0$ and drop it for ease of exposition; let $K=k_{l_0}$ be a successful iteration large enough that, for all $k\ge K$, the bounds of these results hold and $\varsigma_k=\sigmax$. For $j\ge l_0$ the penalty parameter no longer changes, so the inequality of Lemma~\ref{lem: bound successful Psi and error} reads
\[
\Psi_{k_{j+1}} (\varsigma_{k_{j+1}}, \theta_{k_{j+1}}) \leq \Psi_{k_j}(\varsigma_{k_j}, \theta_{k_j})+ \frac{ \bar D_{k_j}- \eta_1( \Mq_{k_j} - \Ms_{k_j})}{\sigmax} + \frac{\theta_{k_j} - \theta_{k_{j+1}} }{\sigmax}L_{k_{j+1}},
\]
where $L_k=\sum_{i=1}^{\pI}\ln V_{k,i}$ as in Lemma~\ref{lem: bound successful Psi and error}. By Lemma~\ref{lem: V bounded},
\[
L_{k_{j+1}} \leq \pI \ln \max\{ 1, \CuV\} =: C_L,
\]
and, as in the proof of Lemma~\ref{lem: V bounded}, $\bar D_{k_j}- \eta_1( \Mq_{k_j} - \Ms_{k_j})\le-\frac{1}{2}\eta_1\kmav\Delta_{k_j}^2$. Summing over $j=l_0,\dots,l-1$ for an arbitrary $l>l_0$, and using $\theta_{k_j} - \theta_{k_{j+1}}\ge0$, $\sum_{j=l_0}^{l-1}(\theta_{k_j} - \theta_{k_{j+1}})\le\theta_0$ and Corollary~\ref{cor: lb Psi}, we obtain
\[
-\kPsi\le\Psi_{k_l} (\varsigma_{k_l} ,\theta_{k_l}) \leq \Psi_{K}(\varsigma_{K} ,\theta_{K}) -  \frac{\eta_1\kmav}{2\sigmax} \sum_{j = l_0}^{l-1} \Delta_{k_j}^2 + \frac{C_L\theta_0} {\sigmax}.
\]
Since $l$ is arbitrary, $\sum_{j\ge l_0}\Delta_{k_j}^2<\infty$, and hence $\Delta_{k_j}\to0$ along the successful iterations. Finally, the radius can increase only at a successful iteration, and then by a factor of at most $\trinc$, so $\Delta_k\le\trinc\Delta_{k_j}$ for $k_j<k\le k_{j+1}$. Therefore $\Delta_k\to0$.
\qed
\end{proof}

\begin{proof}[of Lemma~\ref{lem: wsc lemma 8}]
    Let $\Omega_0$ be the union of the null sets of Theorem~\ref{th: ineq grad est accuracy}, Lemma~\ref{lem: wsc lemma 1}, Lemma~\ref{lem: V bounded}, Corollary~\ref{cor: WSC lemma 3} and Lemma~\ref{cor: wsc cor 1}. Fix $\omega\notin\Omega_0$ and drop it for ease of exposition; let $K$ be large enough that, for all $k\ge K$, $\|\bG_k - \nabla f_k\|\le \kmge\Delta_k$, $|\Phis_k - \Ms_k|\le\ke(1+\varsigma_k)\Delta_k^2$ and $\Mq_k- \Ms_k \ge \kmtb(\Mtq_k - \Mtt_k)$. Since $\{\varsigma_k\}$ is nondecreasing and eventually equal to $\sigmax$, we have $\varsigma_k\le\sigmax$ for all $k$, hence $|\Phis_k - \Ms_k|\le C_\phi\Delta_k^2$ for all $k\ge K$. Take $k\ge K$ and suppose that the trust-region radius is small relative to the criticality measure, that is,
    \[
    \Delta_k < C_\Delta \pi_k.
    \]
    Note that $C_\Delta \leq \frac{1}{\mu}$ implies $\mu \Delta_k \leq \pi_k$, so the criticality success criteria (Alg~\ref{alg: sqp} Line \ref{alg line: crit}) holds. All that remains to show is that the criteria $\rho_k \geq \eta_2$. First note that we can bound the criticality measure 
    \begin{align*}
       \pi_k  &= \|(\sfABN_k)^\top \bGB_k\| + \|\bcB_k\|\\
        & \le \|\bGB_k\| + \|\bcB_k\|\quad \text{($\|\sfABN_k\|=1$)}\\
        &\le\| \bGB_k - \bgB_k\| + \|\bgB_k\| + \|\bcB_k\| \quad \text{(triangle ineq)}\\
        & \leq \|\bG_k - \nabla f_k \| + \theta_k \|\bone\|+ \kug + \kuc + \kuh + \CuV\\
        & \leq \kmge\Delta_\mathrm{max} + \sqrt{\pI}\theta_0+ \kug + \kuc + \kuh + \CuV\\
        & \leq C_\pi,
    \end{align*}
    where 
    \[
    C_\pi : = \kmge\Delta_\mathrm{max} + \sqrt{\pI}\theta_0+ \kug + \kuc + \kuh + \CuV.
    \]
    We again divide into two cases depending on the size of the constraint residual. 
    % Define 
    %  \[
    % \Crcs := \frac{1}{2 \left ( 1+ \frac{\kuHB}{\kbon}\right )},
    % \]
    % and 
    Suppose  $\|\bcB_k\| \geq \Crcs \pi_k$. 
    % Also define 
    %    \[
    % \hatan:=  \min \left (\an,\frac{\an \ab}{\Delta_\mathrm{max}} \right ).
    % \]
    Then by Corollary~\ref{cor: wsc lemma 5} we have 
    \begin{align*}
        \Mq_k - \Ms_k &\geq \frac{1}{2}\ap \varsigma_k \kncr \kABmin \min \left(\hatan\Delta_k,\frac{\kABmin\|\bcB_k\|}{\CABmax^2}\right)\\
        & \geq \frac{1}{2}\ap \varsigma_k \kncr \kABmin \min \left(\hatan\Delta_k,\frac{\kABmin\Crcs}{\CABmax^2}\pi_k\right).
    \end{align*}
    Since $C_\Delta \leq \frac{\kABmin \Crcs}{\CABmax^2 \hatan}$, we know
    \[
    \hatan \Delta_k \leq \frac{\kABmin\Crcs}{\CABmax^2}\pi_k,
    \]
    so our bound becomes 
    \begin{align*}
         \Mq_k - \Ms_k &\geq \frac{1}{2}\ap \varsigma_k \kncr \kABmin \hatan\Delta_k  \geq \krhoone \Delta_k,
    \end{align*}
    for
    \[
    \krhoone :=  \frac{1}{2}\ap \varsigma_0 \kncr \kABmin \hatan\quad\text{(recall that $\varsigma_k\ge\varsigma_0$)}.
    \]
    Then we have by Lemma~\ref{lem: wsc lemma 1} and $\Phiq_k=\Mq_k$
    \begin{align*}
        |1 - \rho_k| &\leq \frac{|\Phis_k - \Ms_k|}{|\Mq_k - \Ms_k|} \leq \frac{C_\phi\Delta_k^2}{\krhoone \Delta_k} \leq \frac{C_\phi}{\krhoone}\Delta_k \leq \frac{C_\phi C_\Delta C_\pi}{\krhoone},
    \end{align*}
    where the last inequality follows from $\Delta_k < C_\Delta \pi_k \leq C_\Delta C_\pi $. Since 
    \[
    C_\Delta \leq \frac{(1-\eta_2) \krhoone}{C_\phi C_\pi},
    \]
    we have that 
    \[
    |1- \rho_k| < 1- \eta_2,
    \]
    and thus iteration $k$ is very successful. On the other hand, suppose $\|\bcB_k\| < \Crcs \pi_k$. By Corollary~\ref{cor: wsc lemma 2} we have that 
    \begin{equation}
        \|\bsn_k\| \leq \frac{\|\bcB_k\|}{\kbon} < \frac{\Crcs}{\kbon}\pi_k.
    \end{equation}
    We also have 
    \begin{equation}
        \|(\sfABN_k)^\top \bGB_k\| = \pi_k - \|\bcB_k\| > (1- \Crcs) \pi_k.
    \end{equation}
    Next note that 
    \begin{align*}
        \|\bGBN_k\| & = \|(\sfABN_k)^\top (\bGB_k + \sfHB_k \bsn_k) \|\\
        & \geq \|(\sfABN_k)^\top \bGB_k\| - \| (\sfABN_k)^\top \sfHB_k \bsn_k\| \quad \text{(reverse triangle)}\\
        & \geq \|(\sfABN_k)^\top \bGB_k\| - \|\sfHB_k\bsn_k\|\\
        & \geq (1- \Crcs) \pi_k - \frac{\kuHB\Crcs}{\kbon}\pi_k\\
        & = \left ( 1- \Crcs \left ( 1+\frac{\kuHB}{\kbon}\right)\right )\pi_k\\
        & = \frac{1}{2}\pi_k\quad \text{(by definition of $\Crcs$)}.
    \end{align*}
    (Note: last line follows from $1- \frac{1+a}{2+2a} = \frac{1}{2}$). Define
        \[
    \hatat :=  \min \left (\atg,\frac{\atg \ab}{\Delta_\mathrm{max}} \right ).
    \]
    Then by Assumption~\ref{as: ineq tan cauchy} we have 
    \begin{align*}
          \Mtq_k - \Mtt_k &\geq \frac{\ktcr}{2} \| \bGBN_k \| \min \left \{ \hatat \Delta_k, \frac{\| \bGBN_k\|}{\kuHB} \right \} \geq\frac{\ktcr}{4}\pi_k \min \left \{ \hatat \Delta_k, \frac{\pi_k}{2\kuHB}\right \}.
    \end{align*}
    Since 
    \[
    C_\Delta \leq \frac{1}{2\hatat \kuHB},
    \]
    we can ensure
    \[
    \hatat \Delta_k < \hatat C_\Delta \pi_k \leq \frac{\pi_k}{2 \kuHB}.
    \]
    So,
    \begin{align*}
     \Mtq_k - \Mtt_k &\geq \frac{\ktcr \hatat}{4}\pi_k \Delta_k  \geq \krhotwo \pi_k \Delta_k
        \end{align*}
    for 
    \[
    \krhotwo: = \frac{\ktcr \hatat}{4}
    \]
    Then by Corollary~\ref{cor: WSC lemma 3}
    we have 
    \begin{equation}
        \Mq_k - \Ms_k \geq \kmtb%\frac{\ktcr}{2}
        \krhotwo\pi_k \Delta_k,
    \end{equation}
     which implies
    \begin{align*}
        |1 - \rho_k| &\leq \frac{|\Phis_k - \Ms_k|}{|\Mq_k - \Ms_k|}\leq \frac{C_\phi\Delta_k^2}{\kmtb%\frac{\ktcr}{2}
        \krhotwo\pi_k \Delta_k}\leq \frac{C_\phi \Delta_k}{\kmtb \krhotwo\pi_k}< \frac{C_\phi C_\Delta}{\kmtb \krhotwo},
    \end{align*}    
    where the last inequality follows from $\Delta_k<C_\Delta \pi_k$. Finally since 
     \[
    C_\Delta \leq \frac{(1-\eta_2)\kmtb \krhotwo}{C_\phi},
    \]
    we have 
    \[
    |1- \rho_k| < 1- \eta_2,
    \]
    proving $k$ must be very successful and completing the proof for $C_\Delta$ as defined. 
\qed
\end{proof}

\bibliographystyle{plain}
\bibliography{refs}
\vspace{0.5in}

\end{document}